\documentclass[11pt,letterpaper,reqno]{amsart}
\usepackage[T1]{fontenc}
\usepackage{lmodern}
\usepackage[letterpaper,margin=1in,headheight=14pt,headsep=18pt]{geometry}
\usepackage{amsmath,amssymb,amsthm}
\usepackage[expansion=false]{microtype}
\usepackage[hidelinks,bookmarksnumbered=true]{hyperref}
\newtheorem{theorem}{Theorem}[section]
\newtheorem{lemma}[theorem]{Lemma}
\newtheorem{corollary}[theorem]{Corollary}
\newtheorem{proposition}[theorem]{Proposition}
\theoremstyle{definition}
\newtheorem{example}[theorem]{Example}
\theoremstyle{remark}
\newtheorem{remark}[theorem]{Remark}
\DeclareMathOperator{\Soc}{Soc}
\DeclareMathOperator{\Ann}{Ann}
\DeclareMathOperator{\End}{End}
\DeclareMathOperator{\GKdim}{GKdim}
\DeclareMathOperator{\gr}{gr}
\newcommand{\Sym}{\mathfrak S}
\newcommand{\ann}{\operatorname{ann}}
\newcommand{\Q}{\mathbb Q}
\newcommand{\Z}{\mathbb Z}

\newcommand{\kron}{\otimes_k}
\newcommand{\op}{\mathrm{op}}
\newcommand{\DOI}[1]{\href{https://doi.org/#1}{\textup{doi:}\nolinkurl{#1}}}
\allowdisplaybreaks[2]
\title{Fully Prime Rings III}
\author{Hisaya Tsutsui}
\address{Department of Mathematics, Embry-Riddle Aeronautical University, Prescott, Arizona, USA}
\email{Hisaya.Tsutsui@erau.edu}
\date{}
\begin{document}
\begin{abstract}
Building on the foundations laid in our earlier papers \emph{Fully Prime Rings} and \emph{Fully Prime Rings II}, we further investigate the structure and construction of fully prime rings, that is, prime rings in which every nonzero proper ideal is also prime. We prove that, without assuming any chain conditions, every fully prime, fully right bounded ring is von Neumann regular, has a well-ordered ideal lattice, and has right and left primitive nonzero factor rings. In fact, for fully prime rings, the fully right bounded, fully left bounded, right semi-Artinian and left semi-Artinian conditions are equivalent.

For a prime $k$-algebra $A$ with a unique nonzero proper ideal $I$, where $A/I\cong k$ and $\operatorname{End}_{A\text{-}A}(I)=k$, we determine the entire ideal lattice of its finite tensor powers. Under a torsion-free module hypothesis, which is automatic when $A$ is a domain, and assuming that $n!$ is invertible in $k$, we prove that $(A^{\otimes n})^{\mathfrak S_n}$ is fully prime with exactly $n$ nonzero proper ideals. Both ideal classifications are preserved under arbitrary field extensions.

Among other things, we construct a fully prime domain that is right and left bounded and right and left Goldie but is not even semiprimitive. We also construct affine, strongly right and left Noetherian domains with prescribed finite ideal chains and Gelfand--Kirillov dimension $2n$. We also show that every right Noetherian fully prime algebra of finite Gelfand--Kirillov dimension has only finitely many ideals and is primitive on both sides. Further structure theorems for fully idempotent and almost fully prime rings are also established.
\end{abstract}
\maketitle
\enlargethispage{2pt}

\section{Introduction}

A ring is called fully prime if every ideal is prime (that is, the ring is prime and every proper ideal is a prime ideal). In our earlier paper \emph{Fully Prime Rings} \cite{blair}, we characterized these rings by the fact that every two-sided ideal is idempotent and the ideal lattice is linearly ordered. In \emph{Fully Prime Rings II} \cite{tsutsuiII}, we investigated related classes, including fully idempotent and almost fully prime rings. Both appeared in Communications in Algebra. Here we develop the structure theory without ascending chain conditions and construct rings with prescribed finite ideal lattices.

It was shown that fully prime right FBN rings are simple Artinian and fully idempotent right FBN rings are semisimple Artinian \cite[Theorem~3.4]{blair}, \cite[Theorem~1.5]{tsutsuiII}, where right FBN means right Noetherian and fully right bounded. The right Goldie version for fully prime rings was observed in \cite[p.~144]{survey}. Our first main result removes these finiteness assumptions: a fully prime, fully right bounded ring has well-ordered ideals and primitive nonzero factors with nonzero socles on both sides. Being fully right bounded, fully left bounded, right semi-Artinian and left semi-Artinian are equivalent for fully prime rings, and any of these conditions implies von Neumann regularity (Theorem~\ref{thm:main} and Corollary~\ref{cor:sides}). The possible order types are exactly $\kappa+2$ for ordinals $\kappa$. Their realization also follows from Baccella \cite{baccella95,baccella10,baccella23}; Theorem~\ref{ex:infinite} provides a direct matrix construction. In contrast, we construct a fully prime domain that is right and left bounded and right and left Goldie, but is neither fully right nor fully left bounded and is not even semiprimitive (Theorem~\ref{ex:ultra}).

Our second main result concerns a prime algebra $A$ with a unique nonzero proper ideal $I$, $A/I\cong k$ and $\End_{A\text{-}A}(I)=k$. Gogi\'c \cite{Gogic} determined when the tensor product of two nearly simple algebras has only the expected ideals. Under our hypotheses, Theorem~\ref{thm:tensorlattice} classifies all ideals of finite tensor powers by upward-closed families in the Boolean lattice. Theorem~\ref{thm:general} then classifies all ideals of the symmetric fixed algebra $(A^{\otimes n})^{\Sym_n}$, provided $n!$ is invertible in $k$ and $A$ satisfies a torsion-free module hypothesis, which is automatic for domains. The fixed algebra is fully prime, with exactly $n$ nonzero proper ideals, explicit generators and factor maps. Theorem~\ref{thm:basechange} shows that both classifications persist under arbitrary field extensions, even when the extended algebra is not assumed to be a domain. The standard identification of fixed rings with corners and the compatibility of invariants with scalar extension are used here (cf. \cite[Sections~3 and~8]{WL}); our result determines the entire ideal lattice of the fixed algebra, not merely the scalar-extension isomorphism. No filtration or chain condition is required. Examples~\ref{ex:infiniteweyl} and \ref{ex:quaternion} illustrate the generality with non-Noetherian algebras and a real domain that acquires zero divisors over $\mathbb C$.

Hirano \cite{Hirano} constructed domains with finite chains of completely prime ideals. The existence of right Noetherian fully prime rings with more than one nonzero proper ideal was raised in \cite[Section~2]{Tsutsui2014} (Problem~2 there asks about a particular construction). Kase's infinite-chain Noetherian domain \cite{kase} has finite factors of all these chain lengths. Accordingly, we do not claim mere existence of finite chains as new. Kase's example is primitive on neither side, so the general primitivity assertion in \cite[p.~87]{TsutsuiEMI2023} does not hold (see \cite[Section~8.1]{kase}). The filtered version of our construction yields strongly right and left Noetherian rings; its application to a rank-one generalized Weyl algebra gives affine domains of Gelfand--Kirillov dimension $2n$ and faithful simple modules of Gelfand--Kirillov dimension $n$ (Theorems~\ref{thm:filtered}, \ref{thm:affine} and \ref{thm:module}). Section~\ref{sec:rank} relates these algebras to rational Cherednik algebras. Theorem~\ref{thm:kase} distinguishes the family from Kase's finite factors by finite generation, growth and both strongly Noetherian conditions. Proposition~\ref{prop:drop} shows that a right Noetherian fully prime algebra of finite Gelfand--Kirillov dimension $d$ has at most $\lfloor d\rfloor$ nonzero proper ideals and is primitive on both sides. Proposition~\ref{prop:regular} and its consequences relate the ideal generators to principal one-sided ideals containing no nonzero two-sided ideal.

Finally, extending the second paper, we obtain a subdirect representation for fully idempotent, fully right bounded rings and a criterion for them to be regular (Proposition~\ref{prop:semiprim} and Theorem~\ref{thm:idempsemi}). An almost fully prime ring is fully right bounded if and only if it is fully left bounded; its prime radical is zero or a unique nonzero square-zero minimal ideal, and the quotient by it is regular and semi-Artinian on both sides (Theorem~\ref{thm:almost}). Examples show that neither of these related classes needs to have a finite ideal lattice. These structure results do not assume ACC.

\section{Preliminaries}

Throughout, all rings have an identity \(1\ne0\), except when we explicitly consider an
ideal or a union of corner rings without identity. Modules over rings with
identity are unital. An unqualified \emph{ideal} is two-sided. A domain is a nonzero ring without zero divisors.
A ring \(R\) is \emph{fully prime} if every ideal is prime (that is, \(R\) is prime and each proper ideal is a prime ideal). It is \emph{fully idempotent} if \(P^2=P\) for every two-sided ideal
\(P\). A ring is \emph{almost fully prime} if every nonzero proper ideal is prime, as in \cite{tsutsuiII,survey}. A right ideal is \emph{essential} if it meets every nonzero right
ideal nontrivially. A prime ring is \emph{right bounded} if each essential
right ideal contains a nonzero two-sided ideal. A ring \(R\) is
\emph{fully right bounded} if \(R/P\) is right bounded for each prime ideal
\(P\). Left-handed terms are defined using the opposite ring. We say
\emph{fully bounded} when both the right and the left conditions hold.

By \cite[Theorem~1.2]{blair}, a nonzero ring is fully prime precisely when its ideals are idempotent and linearly ordered by inclusion; in that case $UV=U\cap V$ for all ideals $U,V$. Both conditions, being fully prime and being fully right bounded, pass to every nonzero factor ring.

Let \(J(R)\) denote the Jacobson radical of \(R\). We write \(H(R)=\bigcap_{0\ne I\lhd R}I\), including \(R\) in the
intersection. In a fully prime ring, \(H(R)\ne0\) is equivalent to
the existence of a least nonzero ideal. We refer to \(H(R)\) as the
heart of \(R\). A right Goldie ring satisfies ACC on right annihilators
and has finite right uniform dimension. An element is called regular
if it is neither a left nor a right zero divisor; a von Neumann regular
ring satisfies \(a=aba\) for some \(b\) for each \(a\). We distinguish
ACC and DCC on two-sided ideals from chain conditions on one-sided ideals.

\begin{lemma}\label{lem:heart}
Let \(R\) be a ring with identity having a least nonzero two-sided ideal
\(H\). If \(J(R)=0\), then \(R\) is right and left primitive.
Every fully prime ring that is Noetherian on at least one side is
semiprimitive.
\end{lemma}
\begin{proof}
The Jacobson radical is the intersection of the annihilators of all
simple right modules, and also of all simple left modules. If none of
the simple right modules were faithful, their annihilators would all
contain \(H\), contrary to \(J(R)=0\). The left-sided proof is identical.
For the second assertion, suppose first that \(R\) is right Noetherian.
Then \(J(R)^2=J(R)\) and \(J(R)\) is finitely generated as a right module.
Nakayama's lemma gives \(J(R)=0\). Use the opposite ring in the left
Noetherian case.
\end{proof}
Both assertions are elementary background results, included for reference; see also \cite{superprime,Tsutsui2014}.
In particular, a semiprimitive fully prime ring with only finitely many
ideals is primitive on both sides. The fully prime condition without semiprimitivity
does not suffice, even when a least nonzero ideal exists.

Recall that \(S\) is \emph{right primitive} if it has a faithful simple
right module. Equivalently, some maximal right ideal \(M\) contains no
nonzero two-sided ideal, because \(\Ann_S(S/M)\) is the largest two-sided
ideal contained in \(M\). Write \(\Soc(S_S)\) for the sum of all minimal
right ideals of \(S\). It is a two-sided ideal, since left multiplication
sends a minimal right ideal to zero or to another minimal right ideal.

We record the following elementary socle criterion for use in the structural results.

\begin{lemma}\label{lem:soc}
A prime right bounded ring \(S\) is right primitive if and only if it
has a minimal right ideal. In that event, \(\Soc(S_S)\) is its least
nonzero two-sided ideal.
\end{lemma}
\begin{proof}
If \(S\) is right primitive, choose a maximal right ideal \(M\)
containing no nonzero two-sided ideal. Since \(S\) is right bounded,
\(M\) is not essential. A nonzero right ideal disjoint from \(M\)
maps isomorphically onto \(S/M\) and is minimal. Conversely a minimal
right ideal \(V\) of a prime ring is faithful, since
\((SV)\Ann_S V=0\) and \(SV\ne0\).
Each nonzero two-sided ideal \(P\) is essential on the right. For each
nonzero right ideal \(U\), the fact that $S$ is prime gives \(UP\ne0\), as
\((SU)P\ne0\), and \(UP\subseteq U\cap P\). Hence \(P\) contains every
minimal right ideal, proving the last assertion.
\end{proof}

\begin{proposition}\label{prop:ordinary}
Let \(R\) be a fully prime right bounded ring.
\begin{enumerate}
\item Right primitivity implies left primitivity, semiprimitivity,
and \(H(R)=\Soc(R_R)\ne0\).
\item If \(R\) is semiprimitive, then right primitivity is equivalent
to \(H(R)\ne0\).
\item If \(R\) is right Goldie, right primitivity, simplicity and
being simple Artinian are equivalent.
\end{enumerate}
If \(R\) is bounded on both sides, the first two statements have their
left-handed versions, so right and left primitivity are equivalent.
\end{proposition}
\begin{proof}
Lemma~\ref{lem:soc} supplies a minimal right ideal when \(R\) is
right primitive, and identifies its socle as the least nonzero ideal.
A minimal right ideal in a prime ring has the form \(eR\) with
\(e^2=e\ne0\) and \(eRe\) a division ring. Indeed, if \(V\) is a minimal
right ideal, \(V^2\ne0\) since $R$ is prime, and a nonzero left multiplication
on \(V\) by an element of \(V\) is an automorphism.
Choosing \(e\in V\) with \(ue=u\) for such an element \(u\) yields
\(e^2=e\) by injectivity. Then \(eR=V\) and \(eRe\) is a division
ring by Schur's lemma. For \(0\ne x\in Re\), the fact that $R$ is prime gives
\(erx\ne0\) for some \(r\), and its inverse in \(eRe\) shows
\(e\in Rx\). Consequently \(Re\) is a faithful simple left module.
The converse in (2) is Lemma~\ref{lem:heart}.

For (3), if \(R\) is right primitive then its nonzero socle is an
essential right ideal and contains a regular element \(c\) by
Goldie's theorem. As \(cR\) is contained in the socle, it is semisimple;
it is isomorphic to \(R_R\) by multiplication by \(c\).
Thus \(R_R\) is semisimple; since it is cyclic it has finite length.
Since $R$ is prime, it is simple Artinian.
If \(R\) is simple and right bounded, the only essential right
ideal is \(R\). For any right ideal \(L\), a right ideal maximal
among those disjoint from \(L\) has essential sum with \(L\), hence
their sum is all of \(R\). Thus every right ideal is a direct
summand and \(R\) is semisimple Artinian and prime, hence simple Artinian.
The reverse implications are immediate.
\end{proof}

Part (3) is a classical equivalence recorded in \cite[p.~9]{onesided}; the other parts collect the consequences of Lemmas~\ref{lem:heart} and \ref{lem:soc} that we use below.
The observation in (2) is useful when comparing Goldie examples:
a nonsimple semiprimitive fully prime right bounded right Goldie ring
must have zero heart. Consequently, in the semiprimitive fully prime right bounded case, DCC on two-sided ideals implies primitivity on both sides, and with the right Goldie condition it implies that the ring is simple Artinian.

\section{Fully prime, fully right bounded rings}

\begin{lemma}\label{lem:ar}
If \(R\) is fully prime and fully right bounded, then
\[
                 I\cap P=IP
\]
for every right ideal \(I\) and every two-sided ideal \(P\) of \(R\).
\end{lemma}
\begin{proof}
Write \(U=I\cap P\). Suppose \(IP\subsetneq U\). By Zorn's lemma there
is a right ideal \(L\) maximal subject to \(IP\subseteq L\) and
\(L\cap U=IP\). Thus \((U+L)/L\) is essential in \(R/L\). Indeed, each
right ideal properly containing \(L\) contains a member of \(U\setminus L\).

Let \(Q=\Ann_R(R/L)\), the largest two-sided ideal contained in \(L\).
It is proper and therefore prime. In \(R/Q\) the inverse image
\((U+L)/Q\) of the essential submodule \((U+L)/L\) is an essential right
ideal: a nonzero right ideal of \(R/Q\) either lies in \(L/Q\) or has nonzero
image meeting \((U+L)/L\). Since \(R/Q\) is right bounded, it contains, inside \((U+L)/Q\),
a nonzero ideal \(D/Q\). We obtain
\[
              DP\subseteq(U+L)P\subseteq IP+L=L .
\]
The ideal \(DP\) is therefore contained in \(Q\). As \(D\nsubseteq Q\),
the fact that $Q$ is prime gives \(P\subseteq Q\subseteq L\). This puts \(U\) in \(L\),
contrary to \(L\cap U=IP\subsetneq U\).
\end{proof}

\begin{corollary}\label{cor:idem}
Under the hypotheses of Lemma~\ref{lem:ar}, every right ideal is
idempotent and the Jacobson radical \(J(R)\) is zero.
\end{corollary}
\begin{proof}
For a right ideal \(I\), the two-sided ideal \(RI\) contains \(I\), so
\(I=I\cap RI=I(RI)=I^2\). For \(a\in J(R)\), this gives
\(a\in(aR)^2=a(RaR)\). Hence \(a=ab\) for some \(b\in RaR\subseteq J(R)\).
Since \(1-b\) is invertible, \(a=0\).
\end{proof}

The assertion about right ideals in Corollary~\ref{cor:idem} was already recorded in \cite[p.~144]{survey}. The statements of \cite[Theorems~6--8]{onesided} hold with the assumption that the ring is fully right bounded rather than merely right bounded; Section~\ref{sec:ordinaryexamples} shows why the latter is insufficient. We use the direct argument above.

This identity also follows by applying the right-module versions of
Rowen's Propositions~3.5.25 and~3.5.38 \cite{rowen}. For a nonzero
finitely generated right module \(M\) and an essential submodule \(N\),
the first proposition applies over the prime right bounded ring
\(R/\Ann_R M\), where \(M\) is faithful. It follows that
\(\Ann_R N=\Ann_R M\). Thus \(NP=0\) implies \(MP=0\), as required in
the second proposition. Its right Artin--Rees inclusion is
\(I\cap P^n\subseteq IP\) for a suitable \(n\geq1\). Since \(P^n=P\),
this is the equality in Lemma~\ref{lem:ar}. The argument requires the
prime factor \(R/\Ann_R M\) to be right bounded.

The countable-ideal criterion with the left-sided hypothesis was recorded in \cite[Proposition~3]{TsutsuiRIMS2026}. The following obstruction to descending chains is all that is needed here. Its proof adapts the Fisher--Snider method \cite{FS}; the underlying local primitivity argument was developed in joint work with Yasuyuki Hirano. Here we restrict the argument to the fully right bounded setting.

\begin{lemma}\label{lem:count}
Let \(S\) be a fully prime, fully right bounded ring. If
\(H_1\supseteq H_2\supseteq\cdots\) are nonzero two-sided ideals of \(S\), then
\(\bigcap_{n\geq1}H_n\ne0\).
\end{lemma}
\begin{proof}
Suppose that the intersection is zero. By linear ordering, every nonzero ideal contains some \(H_n\). Choose \(0\ne a_1\in H_1\), and inductively choose \(0\ne a_{n+1}\in H_{n+1}a_n\); the latter product is nonzero by primeness. By Corollary~\ref{cor:idem}, \((a_nS)^2=a_nS\), so there is \(b_n\in Sa_nS\subseteq H_n\) with \(a_nb_n=a_n\). For \(m\geq n\), \(a_m\) is a left multiple of \(a_n\), and hence \(a_m(1-b_n)=0\). The right ideal \(L=\sum_{n\geq1}(1-b_n)S\) is proper, because any finite sum representing \(1\) would be annihilated on the left by some nonzero \(a_m\). Choose a maximal right ideal \(M\) containing \(L\). It cannot contain any \(H_n\), since then it would contain both \(b_n\) and \(1-b_n\). Consequently \(M\) contains no nonzero ideal and is not essential by right boundedness. A nonzero right ideal disjoint from \(M\) maps isomorphically onto \(S/M\), and is therefore minimal. Each nonzero two-sided ideal contains every minimal right ideal of a prime ring, by Lemma~\ref{lem:soc}. This contradicts the assumed zero intersection of the \(H_n\).
\end{proof}

\begin{theorem}\label{thm:main}
Let \(R\) be a fully prime, fully right bounded ring with identity.
\begin{enumerate}
\item \(R\) satisfies DCC on two-sided ideals. Every descending chain of
two-sided ideals stabilizes. Indeed, these ideals are well ordered by inclusion.
\item For every proper two-sided ideal \(P\) of \(R\), the factor ring \(R/P\)
is right primitive, and its right socle is its least nonzero two-sided ideal.
Taking \(P=0\) gives the assertion for \(R\) itself.
\end{enumerate}
\end{theorem}
\begin{proof}
Suppose \(P_1\supsetneq P_2\supsetneq\cdots\) is a sequence of two-sided
ideals. Set
\[
 K=\bigcap_{n\geq1}P_n,\qquad S=R/K,\qquad H_n=P_n/K .
\]
Here \(K\) is the intersection of the chosen chain and is allowed to be
zero. For each \(n\) one has \(K\subseteq P_{n+1}\subsetneq P_n\).
Consequently \(H_n\ne0\) for all \(n\), whereas
\(\bigcap_{n\geq1}H_n=(\bigcap_{n\geq1}P_n)/K=0\).
The quotient \(S\) is fully prime and fully right bounded, contradicting Lemma~\ref{lem:count}.
This proves DCC. Since the ideals are linearly ordered, every nonempty
family of them has a least member: otherwise one could choose
successively smaller members and obtain the forbidden sequence.

Let \(H\) be the least nonzero two-sided ideal of \(R\). By Corollary~\ref{cor:idem}, \(J(R)=0\), and Lemma~\ref{lem:heart} gives right and left primitivity. Lemma~\ref{lem:soc} identifies its right socle. Applying the same
argument to \(R/P\) proves the conclusion for each proper ideal \(P\).
\end{proof}

Theorem~\ref{thm:main} does not in itself bound the number of two-sided ideals. If the
well-ordered set of ideals is infinite, its successive least elements
give an infinite strictly ascending sequence. If ACC on two-sided ideals
is imposed as well, the set is finite.

\begin{corollary}\label{cor:sides}
For a fully prime ring \(R\), the following conditions are equivalent:
\begin{enumerate}
\item \(R\) is fully right bounded.
\item \(R\) is fully left bounded.
\item Every nonzero factor ring has a minimal right ideal.
\item Every nonzero factor ring has a minimal left ideal.
\item \(R\) is right semi-Artinian.
\item \(R\) is left semi-Artinian.
\end{enumerate}
When these conditions hold, \(R\) is von Neumann regular and every nonzero
factor ring is right and left primitive.
\end{corollary}
\begin{proof}
Theorem~\ref{thm:main} supplies the minimal right ideals in the factors.
Conversely, the nonzero right socle of a prime factor is a two-sided
ideal contained in every essential right ideal, so that factor is right
bounded.

The argument in Proposition~\ref{prop:ordinary} shows that in a
prime ring a minimal right ideal entails a minimal left ideal.
The opposite-ring argument proves the converse. Applying Theorem~\ref{thm:main}
to the opposite ring proves the equivalence of the first four conditions.

For any proper right ideal \(L\) of \(R\), put \(Q=\Ann_R(R/L)\). The
nonzero two-sided ideal \(\Soc((R/Q)_{R/Q})\) cannot be contained in
\(L/Q\), because \(Q\) is the largest ideal in \(L\). Some minimal right
ideal therefore has a nonzero, hence simple, image in \(R/L\).
Every nonzero right module has a nonzero cyclic submodule of this form.
This proves that \(R\) is right semi-Artinian, meaning that every nonzero
right module contains a simple submodule. The left assertion follows by
symmetry. Conversely, if \(R\) is right semi-Artinian, any nonzero
quotient ring \(R/P\), viewed as a right \(R\)-module, has a simple
submodule, which is a minimal right ideal of \(R/P\).
The left-handed assertion follows in the same way.
Thus all six conditions are equivalent.

For regularity, first note that the right socle of a prime ring \(S\)
is a regular ideal. Each minimal right ideal is generated by an
idempotent and splits in \(S_S\). A finite sum of minimal right ideals
also splits. At each step project the next summand onto a complement of
the preceding sum. Its image is zero or is a minimal right ideal, which
itself splits in that complement. For \(a\in\Soc(S_S)\), the cyclic
submodule \(aS\) lies in a finite semisimple sum, so it too is a finite
sum of minimal right ideals. Hence \(aS=eS\) for some idempotent \(e\).
Writing \(e=ab\) gives \(aba=a\). Replacing \(b\) by \(bab\) gives an
inner inverse belonging to the socle.

Choose by Zorn's lemma an ideal \(T\) maximal among the regular ideals
of \(R\); unions of chains of such ideals are regular. If \(T\ne R\),
the nonzero socle of \(R/T\) is regular by the preceding paragraph.
Its inverse image \(U\) is also regular. Indeed, for \(a\in U\), choose
\(b\in U\) so that \(d=a-aba\in T\), then \(c\in T\) with \(dcd=d\).
The identity
\[
           a\bigl[b+(1-ba)c(1-ab)\bigr]a=aba+dcd=a
\]
gives an inner inverse in \(U\). This contradicts \(T\subsetneq U\).
Thus \(R\) is regular.
\end{proof}

In particular, the right Goldie case gives the earlier simple Artinian result \cite[p.~144]{survey}, by Proposition~\ref{prop:ordinary}.

\section{Well-ordered ideal lattices and matrix constructions}

For a unital algebra \(T\) over a field \(k\), let
\(M_{\mathrm{fin}}(T)\) denote the ring of matrices indexed by the
positive integers with only finitely many nonzero entries. We write
\(E_{ij}\) for its matrix units.

\begin{example}[The finitary example of \cite{blair}]\label{ex:finite}
Let $F=M_{\mathrm{fin}}(k)$ and $A=k1+F$, where $1$ is the infinite identity matrix. Its only ideals are $0,F,A$: for any nonzero $a\in A$, $E_{pi}aE_{jq}=a_{ij}E_{pq}$ extracts a nonzero entry and yields all matrix units. The ideals are idempotent and form a chain, so $A$ is fully prime. The rank-one corners $E_{ii}AE_{ii}=kE_{ii}$ give minimal right and left ideals, so $A$ is bounded on both sides. Its only other prime factor is $k$. Therefore $A$ is fully bounded, primitive on both sides and regular. However, the row ideals $L_m=\bigoplus_{i\ge m}E_{ii}A$ form an infinite strictly descending chain of right ideals, and the direct sum of the row ideals shows infinite right uniform dimension. Thus the DCC conclusion of Theorem~\ref{thm:main} is specific to two-sided ideals.
\end{example}

\begin{theorem}\label{ex:infinite}
For any ordinal \(\kappa\) and field \(k\) there is a unital, fully prime,
fully bounded \(k\)-algebra \(R_\kappa\) whose complete ideal lattice,
ordered by inclusion, has order type \(\kappa+2\).
Its proper ideals can be indexed as
\[
0=P_0\subsetneq P_1\subsetneq\cdots\subsetneq P_\alpha
\subsetneq\cdots\subsetneq P_\kappa .
\]
The indexing is continuous at nonzero limit ordinals. The right and left
socles of \(R_\kappa/P_\alpha\) both equal \(P_{\alpha+1}/P_\alpha\), with
\(P_{\kappa+1}=R_\kappa\). For \(\kappa>0\), the ring is neither right
nor left Noetherian and has infinite right and left uniform dimension.
In particular, for infinite \(\kappa\) the two-sided ideal chain may be
arbitrarily large, despite DCC.
\end{theorem}
\begin{proof}
Start with $A_0=k$. At a successor ordinal and at a nonzero limit ordinal, respectively, define
\[
 A_{\beta+1}=k1_{\beta+1}\oplus M_{\mathrm{fin}}(A_\beta),
 \quad x\mapsto xE_{11};
 \qquad A_\lambda=k1_\lambda\oplus B_\lambda,
 \quad B_\lambda=\bigcup_{\beta<\lambda}A_\beta .
\]
Here the scalar summands act by scalar multiplication. Each embedding is a possibly nonunital corner embedding; the limit formula is the unitization of the indicated union. Put $R=A_\kappa$ and let $e_\beta$ be the image in $R$ of the identity of $A_\beta$.

At a successor stage every proper ideal is contained in the finitary matrix ideal: if an element $\mu1+x$ belongs to an ideal and $\mu\ne0$, multiplication by $E_{jj}$ on both sides at an index outside the finite support of $x$ gives $\mu E_{jj}$. This generates the whole finitary ideal, hence the original ideal also contains $1$. Matrix units extract and move entries, so the proper ideals are exactly $M_{\mathrm{fin}}(D)$ for ideals $D$ of $A_\beta$, including $A_\beta$. Their contractions to $A_\beta$ are $D$, and $M_{\mathrm{fin}}(D)^2=M_{\mathrm{fin}}(D^2)$. At a limit stage every proper ideal is contained in $B_\lambda$: if it contains $\mu1_\lambda+x$ with $\mu\ne0$ and $x\in A_\beta$, compressing to $A_{\gamma+1}$ by its identity ($\beta\le\gamma$, $\gamma+1<\lambda$) gives an element outside the finitary ideal of this successor stage. The successor calculation puts all of $A_{\gamma+1}$ in the ideal. These stages are cofinal, so the ideal contains $B_\lambda$ and then $1_\lambda$.

For each $\alpha\le\kappa$, let $D_\alpha$ denote the largest proper ideal at stage $\alpha$: $D_0=0$, $D_{\beta+1}=M_{\mathrm{fin}}(A_\beta)$, and $D_\lambda=B_\lambda$ at a nonzero limit. Extend $D_\alpha$ at each subsequent successor by taking finitary matrices over the current ideal and at each later limit by taking the union of the earlier extensions. Each $D_\alpha$ is idempotent (at a limit every element belongs to a unital corner). The successor contraction formula makes the extensions compatible, proper and idempotent; unions of the nested ideals are proper in the unitizations and are again idempotent. Let $P_\alpha$ be the resulting ideal of $A_\kappa$. It contains all stages with index less than $\alpha$ but meets each stage at or above $\alpha$ in a proper ideal. In particular,
\[
 e_\beta\in P_\alpha\quad\Longleftrightarrow\quad\beta<\alpha.
\]
For an arbitrary proper ideal $P$ of $R$, take the least $\alpha$ with $e_\alpha\notin P$. The description of the largest proper ideals shows $P\cap A_\alpha=D_\alpha$: at a successor the previous full corner generates the finitary ideal, at a limit $P$ contains every earlier stage, and at zero the contraction is zero. At later successor stages the proper contraction is uniquely determined by its contraction to the preceding corner. At later limits it is contained in the union of preceding stages and is their union of contractions. Thus $P=P_\alpha$ by transfinite induction. The extensions preserve inclusions, and at stage $\delta>\alpha$ the extension of $D_\alpha$ is contained in $D_\delta$. Therefore $P_\alpha\subsetneq P_\delta$, with strictness witnessed by $e_\alpha$. All ideals are idempotent and form this chain, hence $R$ is fully prime.

The corner equality $e_\beta A_\gamma e_\beta=A_\beta$ for $\beta\le\gamma$ follows at successors from the matrix corner and at limits by compression of both the union and the scalar summand. Consequently, in the prime factor $T=R/P_\alpha$, the nonzero image $e$ of $e_\alpha$ has division corner $eTe\cong A_\alpha/D_\alpha\cong k$. This gives a minimal right ideal $eT$: if $0\ne x\in eT$, then $xte\ne0$ for some $t\in T$ because $T$ is prime, and inversion in the corner gives $e\in xT$. Every essential right ideal contains the nonzero right socle. Thus $R$ is fully right bounded, and Corollary~\ref{cor:sides} gives the fully left bounded condition and regularity. Theorem~\ref{thm:main} identifies the right and left socles of $R/P_\alpha$ with its least nonzero ideal. At a limit $\lambda\le\kappa$, the union of $P_\alpha$ for $\alpha<\lambda$ cannot equal any smaller ideal by the strict inclusions, hence is $P_\lambda$. This proves the stated continuity and gives Loewy length $\kappa+1$.

If $\kappa>0$, the infinitely many orthogonal diagonal matrix units of $A_1$ persist in $R$ and generate direct sums of nonzero principal right and left ideals. This proves the assertions about uniform dimension and the two Noetherian conditions.
\end{proof}

The converse restriction on the order type is elementary but worth noting.
By Theorem~\ref{thm:main}, the ideal lattice is well ordered. In a unital
ring with linearly ordered ideals the union of all proper ideals is still
proper, because it omits \(1\). It is therefore the largest proper ideal.
Hence the order type of the proper ideals is a successor ordinal, say
\(\kappa+1\), and the order type of all ideals is \(\kappa+2\).
Theorem~\ref{ex:infinite} realizes precisely these possibilities. This direct construction is a special case of the more general realization results of Baccella \cite{baccella95,baccella10,baccella23}.

\section{Right bounded rings and Goldie counterexamples}\label{sec:ordinaryexamples}

Theorem~\ref{thm:ordinaryacc} gives a criterion for a right bounded ring to be simple Artinian, without assuming that it is fully right bounded. It is the opposite-side chain condition that is decisive in the proof.

\begin{theorem}\label{thm:ordinaryacc}
Let \(R\) be a prime, fully idempotent, right bounded, right Goldie ring. If
\(R\) satisfies ACC on principal left ideals, then \(R\) is simple
Artinian. In particular, if a fully prime ring is Noetherian on both
sides and right bounded, it is simple Artinian.
\end{theorem}
\begin{proof}
Let \(Q\) be the simple Artinian classical right quotient ring of
\(R\) given by Goldie's theorem, and let \(a\in R\) be regular.
The right ideal \(aR\) is essential: given a nonzero element \(x\)
of a right ideal, clear a right denominator in \(a^{-1}x\)
to obtain \(0\ne xs\in aR\) for some regular \(s\in R\).
Since $R$ is right bounded, there is a nonzero two-sided ideal \(I\subseteq aR\).
Since \(a^{-1}I\subseteq R\) and \(I^2=I\), we have
\[
a^{-1}I=(a^{-1}I)I\subseteq I.
\]
Choose a regular element \(c\in I\), using Goldie's theorem for the prime ring $R$. For every integer \(n\geq0\), \(a^{-n}c\in I\subseteq R\).
The left ideals
\[
Rc\subseteq Ra^{-1}c\subseteq Ra^{-2}c\subseteq\cdots
\]
eventually stabilize. If \(a^{-(n+1)}c=ra^{-n}c\) for some \(r\in R\),
cancellation in \(Q\) gives \(a^{-1}=r\in R\).
Hence every regular element is invertible in \(R\); since every element
of \(Q\) is a right fraction, \(R=Q\).
\end{proof}

\begin{remark}\label{rem:obstruction}
The argument uses ACC on principal \emph{left} ideals, rather than merely assuming that the ring is right Noetherian. Its opposite-ring version is valid. If a fully prime right
bounded right Goldie ring \(R\) is not simple Artinian, the same proof
exhibits an infinite strictly ascending chain of principal left ideals.
Furthermore, choose a regular nonunit \(a\) and a nonzero ideal \(I\subseteq aR\).
Then \(aI=I\): inclusion \(aI\subseteq I\) is obvious and the reverse
follows from \(a^{-1}I\subseteq I\). This demonstrates the mechanism that
prevents the principal left chain from terminating. The proof uses the assumption that every two-sided ideal is idempotent, not that the ideals are linearly ordered.
\end{remark}

We recall a published example before proving the counterexample in Theorem~\ref{ex:ultra}.

\begin{example}[Published radical-chain example]\label{ex:radical}
There is a fully prime domain with nonzero Jacobson radical, Goldie on
both sides, Noetherian on neither side, whose two-sided ideal lattice
is well ordered and infinite.
\end{example}
\begin{proof}
Use the unitization of the radical chain domain $S$ of Mazurek and Roszkowska \cite[Example~7 and its application]{chain}, as in \cite[Example~2]{onesided}, with $k=\mathbf F_p$ and ordinal $\omega$. Its two-sided ideals are
\[
 0=I_0\subsetneq I_1\subsetneq I_2\subsetneq\cdots\subsetneq S=\bigcup_{n\ge1} I_n,
\]
all $k$-subspaces, with $J(S)=S$, all nonzero factors domains, and with right and left ideals linearly ordered. In $A=k1\oplus S$, every element outside $S$ is a unit, and $J(A)=S$. The proper ideals are exactly the ideals of $S$ (including $S$). Both $A$ and the quotients by $I_n$ are domains, by the corresponding domain property of $S/I_n$ and the fact that elements outside their radical are units. Hence $A$ is fully prime. Its right and left ideals are linearly ordered, so its uniform dimensions are one; since $A$ is a domain it satisfies both Goldie conditions. The infinite ascending chain excludes either Noetherian condition.
\end{proof}

This example already shows why neither DCC on two-sided ideals nor
the Goldie conditions can give primitivity without further assumptions.
Linear ordering of the right or left ideals does not by itself ensure that the ring is bounded on the corresponding side: a nonzero one-sided ideal might lie strictly below all nonzero two-sided ideals. Theorem~\ref{ex:ultra} uses this published example to construct a related chain domain that is bounded on both sides.

\begin{theorem}\label{ex:ultra}
There exists a fully prime domain \(R\), with identity, that is right
and left bounded and right and left Goldie, has \(J(R)\ne0\), and is
Noetherian on neither side. Moreover, $R$ is neither fully right nor fully left bounded, and its two-sided ideals contain an infinite strictly descending chain with zero intersection.
\end{theorem}
\begin{proof}
Let \(A=k1\oplus S\) and \(\{I_n\}_{n\geq0}\) be as in
Example~\ref{ex:radical}. Fix a nonprincipal ultrafilter \(\mathcal U\)
on the positive integers and set \(B=A^{\mathbb N}/\mathcal U\).
We first check the properties of \(B\) used below.

The right-chain condition on \(A\) says that the principal right ideals
of any two elements are comparable. Equivalently, given \(x,y\in A\),
either \(x=yr\) or \(y=xs\) for some \(r,s\in A\).
For two sequences representing elements of \(B\), one of these two
possibilities holds on a set in \(\mathcal U\); choosing the corresponding
multipliers coordinatewise proves the same property in \(B\).
Comparability of principal right ideals implies comparability of all
right ideals. The left-chain condition follows in the same manner.

In a unital right-chain ring, any element of the two-sided ideal generated
by \(t\) can be written \(rts\) for two ring elements \(r,s\). Indeed,
each summand of a finite sum lies in a principal right ideal \(r_i t A\),
and the largest of these principal ideals contains the sum.
All proper ideals of \(A\) are completely prime, so for every \(x,y\in A\)
at least one of \(x,y\) belongs to \(AxyA\) (also if \(AxyA=A\)).
Thus either \(x=r(xy)s\) or \(y=r(xy)s\) for suitable \(r,s\).
This disjunction passes to \(B\) by the same coordinatewise argument.
It follows that every proper ideal of \(B\) is completely prime; in
particular \(B\) is a domain. The disjunction is also preserved by
quotients, so every nonzero quotient of \(B\) is a fully prime domain.

For each integer \(j\geq0\), define the two-sided ideal
\[
D_j=\{[a_n]\in B:\{n:a_n\in I_{\max(n-j,0)}\}\in\mathcal U\}.
\]
The definition is independent of representatives; closure under addition
and multiplication by arbitrary elements follows coordinatewise.
Each \(D_j\) is proper, since \(1\notin I_m\) for any \(m\).
For \(n>j\), choose \(a_n\in I_{n-j}\setminus I_{n-j-1}\);
these choices show \(D_j\supsetneq D_{j+1}\).
Put
\[
K=\bigcap_{j\geq0}D_j,\qquad R=B/K,\qquad H_j=D_j/K .
\]
Then \(R\) is a nonzero domain, fully prime and a chain ring on both
sides. The \(H_j\) are nonzero ideals, strictly descending with
intersection zero.

If \(L\) is any nonzero right ideal of \(R\), choose \(0\ne x\in L\).
There is a \(j\) with \(x\notin H_j\). By comparability of right ideals,
\(H_j\subseteq L\), since \(L\subseteq H_j\) is impossible.
The argument on the left is identical. Hence every nonzero one-sided
ideal contains a nonzero two-sided ideal. Both Goldie conditions follow
from the domain and chain conditions.

Finally \(B\) is local. In \(A\) each element in \(S\) is a nonunit,
and each element outside \(S\) is a unit. The classes with coordinates in
\(S\) on a set in \(\mathcal U\) form a proper two-sided ideal \(M\).
Every class outside \(M\) is invertible, by choosing inverses on a set
in \(\mathcal U\); every class in \(M\) is a nonunit. Thus \(M=J(B)\).
Since \(D_0\subseteq M\) and \(K\subsetneq D_0\), the quotient is local
with \(0\ne H_0\subseteq J(R)\).
By Lemma~\ref{lem:heart}, $R$ is neither right nor left Noetherian. Since $J(R)\ne0$, Corollary~\ref{cor:sides} also rules out both the fully right bounded condition and the fully left bounded condition.
\end{proof}

Theorem~\ref{ex:ultra} shows that a fully prime ring that is bounded and Goldie on both sides can have a nonzero radical. In particular, \cite[Proposition~4]{TsutsuiRIMS2026} does not hold for a ring that is merely right bounded. The conclusion is valid under the fully right bounded hypothesis (Corollary~\ref{cor:sides}, together with the right Goldie condition), or under the additional chain condition in Theorem~\ref{thm:ordinaryacc}.  

The same example also disproves the implication from strong primeness to simplicity in \cite[Proposition~5]{TsutsuiRIMS2026}, since a domain is strongly prime: every nonzero ideal contains a principal left ideal generated by a nonzero element, whose right annihilator is zero. Under the fully right bounded hypothesis, however, the equivalence holds. Indeed, by Corollary~\ref{cor:sides} and Theorem~\ref{thm:main} (on the opposite side), the least nonzero ideal $H$ is the left socle. If $R$ is strongly prime, then $H$ contains a finitely generated left ideal $L$ with zero right annihilator. As a finitely generated submodule of the socle, $L$ is a finite sum of minimal left ideals and hence a direct summand of $R$ as a left module. Thus $L=Re$ for an idempotent $e\in H$. Since $L(1-e)=0$, we have $e=1$, so $H=R$ and $R$ is simple. Conversely, a simple ring is strongly prime.

The following comparison uses a classical endomorphism ring, rather than a new domain construction.
\begin{example}\label{ex:end}
A right and left bounded ring need not be fully right or fully left bounded,
even for a regular fully prime ring with exactly one nonzero proper
ideal and with primitivity on both sides.
\end{example}
\begin{proof}
Let $V$ be countably infinite-dimensional over $k$, $E=\End_k(V)$ and $F$ its finite-rank ideal. Every nonzero ideal contains $F$ by composition with rank-one operators; for an infinite-rank operator $a$ there are $b,c\in E$ with $cab=1$ (choose $b$ injective onto a subspace on which $a$ is injective, and extend the inverse of $ab$). Hence the ideals are $0,F,E$, and regularity gives the fully prime condition, as in \cite{blair}. Rank-one corners are division rings, so $E$ has minimal right and left ideals and is primitive and bounded on both sides. The simple quotient $E/F$ has infinitely many nonzero orthogonal idempotents, obtained by partitioning a basis into countably many infinite subsets. It is not Artinian, hence is bounded on neither side by Proposition~\ref{prop:ordinary}.
\end{proof}
In particular, regularity and DCC on two-sided ideals do not by themselves imply either of the fully bounded conditions.

\section{Tensor products and symmetric invariants}\label{sec:general}

From this section through Section~\ref{sec:kase}, tensor products of algebras are over a field $k$, unless otherwise specified. In the tensor-product classification the field is arbitrary; in the fixed-ring theorem we require only that the order of the symmetric group be invertible in $k$. Let $A$ be a $k$-algebra satisfying the following assumptions:
\begin{enumerate}
\item $A$ is prime and its only ideals are $0,I,A$, where $I\ne0,A$ and $A/I\cong k$ as $k$-algebras;
\item $\End_{A\text{-}A}(I)=k$.
\end{enumerate}
Write $\epsilon:A\to k$ for the augmentation and $A=k1\oplus I$ as a $k$-vector space. Let $T_n=A^{\otimes n}$ and $S_n(A)=T_n^{\Sym_n}$ under the permutation of tensor factors, with $S_0(A)=k$. In this section abbreviate $S_j(A)$ to $S_j$. For $1\le r\le n$ define
\[
 F_{n,r}=\sum_{\substack{J\subseteq\{1,\ldots,n\}\\ |J|=r}}
 B_1(J)\kron\cdots\kron B_n(J),
 \qquad
 B_i(J)=\begin{cases}I,&i\in J,\\A,&i\notin J,\end{cases}
\]
and put $P_{n,r}=F_{n,r}^{\Sym_n}$; set $F_{n,0}=T_n$, $P_{n,0}=S_n(A)$ and $F_{n,n+1}=P_{n,n+1}=0$.

\subsection{The ideal lattice of the tensor power}

For $J\subseteq [n]=\{1,\ldots,n\}$, let $V_J$ be the tensor product with factor $I$ for indices in $J$ and factor $k1$ elsewhere. The augmentation yields $T_n=\bigoplus_{J\subseteq[n]} V_J$ as a vector space. Put
\[
 E_J=\bigoplus_{K\supseteq J} V_K
     =\bigotimes_{i=1}^n B_i(J),
\]
using the notation above. In particular $E_{[n]}=I^{\otimes n}$ and $E_{\varnothing}=T_n$. Since $I$ is the unique nonzero proper ideal of the prime algebra $A$, $I^2=I$. Hence $E_J E_K=E_{J\cup K}$.

\begin{lemma}\label{lem:tensor}
Put $H_n=I^{\otimes n}\subseteq T_n$. Then $H_n$ is a simple $T_n$-bimodule, faithful on both sides. In particular $T_n$ is prime and every nonzero ideal of $T_n$ contains $H_n$.
\end{lemma}
\begin{proof}
By the assumptions, $I$ is a simple module over $A\otimes A^{\mathrm{op}}$, with endomorphism division ring $k$. The Jacobson density theorem implies that for any finite $k$-linearly independent family $a_1,\ldots,a_m$ in $I$, an operator given by a finite sum of left and right multiplications by elements of $A$ can send the $a_i$ to arbitrary prescribed elements of $I$. If a nonzero $T_n$-subbimodule of $H_n$ contains $z=\sum_{i=1}^m a_i\otimes b_i$, with $a_i\in I$ linearly independent, $b_i\in I^{\otimes(n-1)}$, and $b_1\ne0$, applying such operators in the first tensor factor shows that it contains all $a\otimes b_1$ with $a\in I$. Induction on $n$ then gives all pure tensors, hence all of $H_n$. The case $n=1$ is the hypothesis on $I$.

The left action $A\to\End_k(I)$ is faithful because $A$ is prime, and the same holds for the right action. Tensoring faithful representations over a field gives a faithful action on the tensor product: the natural map $\End_k(V)\otimes\End_k(W)\to\End_k(V\otimes W)$ is injective. Indeed, write a tensor as $\sum_{i=1}^m f_i\otimes g_i$ with the $g_i$ linearly independent. If it acts as zero, then for every $v\in V$ and every $\lambda\in V^*$, applying $\lambda\otimes 1_W$ to its values on $v\otimes w$ for all $w\in W$ gives $\sum_i\lambda(f_i(v))g_i=0$ in $\End_k(W)$. Independence gives $\lambda(f_i(v))=0$ for every $i,v,\lambda$; hence each $f_i=0$. Induction gives faithfulness on both sides of $H_n$. Every nonzero ideal $J$ of $T_n$ has $JH_n\ne0$, and simplicity of $H_n$ gives $JH_n=H_n\subseteq J$. Since $H_n^2=H_n$, the product of two nonzero ideals is nonzero.
\end{proof}

\begin{theorem}\label{thm:tensorlattice}
For each upward-closed family $\mathcal U$ of subsets of $[n]$ let
\[
 L_{\mathcal U}=\sum_{J\in\mathcal U} E_J
               =\bigoplus_{J\in\mathcal U} V_J.
\]
Then $\mathcal U\mapsto L_{\mathcal U}$ is an isomorphism from the lattice of upward-closed families (including the empty family) onto the two-sided ideal lattice of $T_n$. Every ideal is idempotent and
\[
 L_{\mathcal U}L_{\mathcal V}=L_{\mathcal U\cap\mathcal V}
                             =L_{\mathcal U}\cap L_{\mathcal V}.
\]
The prime ideals are precisely
\[
 \ker\pi_K=\bigoplus_{J\not\subseteq K}V_J
 \qquad(K\subseteq[n]),
\]
where $\pi_K:T_n\to A^{\otimes |K|}$ applies the augmentation in the positions outside $K$. Thus $T_n$ is a prime fully idempotent algebra. If it is a domain, then all its prime ideals are completely prime. For $n\ge2$, it is not fully prime.
\end{theorem}
\begin{proof}
For any upward-closed family $\mathcal U$, the direct sum in the statement is an ideal because each $E_J$ is an ideal. Order all subsets of $[n]$ by decreasing cardinality, breaking ties arbitrarily. The sums of the first successive $V_J$ are ideals, and the successive quotients are the simple $T_n$-bimodules $I^{\otimes |J|}$ on which the factors outside $J$ act through the augmentation. Their simplicity is Lemma~\ref{lem:tensor}, with the empty subset giving the simple bimodule $k$. They are pairwise nonisomorphic: the ideal $E_{\{i\}}$ acts as zero on the left of this quotient if $i\notin J$, and acts nontrivially if $i\in J$, since $I^2=I\ne0$. Thus $T_n$ has finite length as a bimodule, with exactly one occurrence of each of these simples, say $M_J$.

For an ideal $L$, let $\mathcal U(L)$ consist of the $J$ for which $M_J$ is a composition factor of $L$. Suppose $J\in\mathcal U(L)$ and $J\subseteq K$. The kernel of $\pi_K$ is the direct sum of the $V_B$ with $B\not\subseteq K$, so has precisely the corresponding composition factors. Hence $\pi_K(L)\ne0$. By Lemma~\ref{lem:tensor}, every nonzero ideal of $A^{\otimes |K|}$ contains $I^{\otimes |K|}$. For $K=\varnothing$ use the field $k$. Consequently $M_K$ occurs in $\pi_K(L)$ and hence in $L$. This proves upward closure.

The ideal $L_{\mathcal U(L)}$ has exactly the same composition factors as $L$. In a finite-length module with all composition multiplicities at most one, submodules with identical composition factors coincide: apply additivity of multiplicities to the sum and intersection of the submodules. Their sum cannot contain any additional factors, as it is a quotient of their direct sum, and their intersection therefore has all their factors. Thus $L=L_{\mathcal U(L)}$. This proves the classification; the product formula follows from $E_J E_K=E_{J\cup K}$ and upward closure.

A proper ideal $L_{\mathcal U}$ is prime if and only if the complement $\mathcal D$ of $\mathcal U$ is closed under unions. Indeed $E_J\not\subseteq L_{\mathcal U}$ means $J\in\mathcal D$, and $E_JE_K=E_{J\cup K}$. If $\mathcal D$ is union-closed and two ideals are not contained in $L_{\mathcal U}$, choose an $E_J$ and an $E_K$ in the respective ideals but not in $L_{\mathcal U}$; their product is not contained either. The nonempty downward-closed family $\mathcal D$ is union-closed exactly when it is all subsets of some $K$. This is precisely the kernel of $\pi_K$. Its quotient is prime by Lemma~\ref{lem:tensor}, and is a domain when $T_n$ is a domain (all smaller tensor powers embed in $T_n$). For $n\ge2$ the ideals $E_{\{1\}}$ and $E_{\{2\}}$ are incomparable.
\end{proof}

For $n=2$, the classification is a special case of Gogi\'c's more general result for two nearly simple algebras \cite[Theorem~3.9]{Gogic}. Indeed the extended centroid of $A$ identifies with $\End_{A\text{-}A}(I)=k$ (every nonzero ideal contains $I$, and a nonzero bimodule map $I\to A$ has image $I$). The two-factor result therefore applies since $A/I\cong k$. Thus the two-factor ideal description is known. Theorem~\ref{thm:tensorlattice} gives a self-contained finite-power extension and explicitly determines products and prime quotients by a composition-factor argument. The subsequent fixed-ring theorem needs a separate argument: restriction to invariants of the tensor-product ideals alone would not establish that these exhaust the ideals of the fixed algebra.

For $n=2$ the six ideals are $0$, $I\otimes I$, $I\otimes A$, $A\otimes I$, their sum and $A\otimes A$; the least nonzero ideal is not prime, so this algebra is not even almost fully prime. The symmetric fixed algebra will instead have a linearly ordered ideal lattice.

\begin{example}\label{ex:nonchain}
Take $A=k1+M_{\mathrm{fin}}(k)$ and $I=M_{\mathrm{fin}}(k)$ as in Example~\ref{ex:finite}. Then $T_n=A^{\otimes n}$ is prime, fully idempotent and fully bounded, with the ideal lattice of Theorem~\ref{thm:tensorlattice}. For $n\ge2$ it is not fully prime; it is regular, semi-Artinian on both sides, and Noetherian on neither side.
\end{example}
\begin{proof}
For a bimodule endomorphism $f$ of $I$, $f(E_{11})\in E_{11}IE_{11}=kE_{11}$. Since $E_{ij}=E_{i1}E_{11}E_{1j}$, the endomorphism is scalar. The theorem applies. Each prime factor is $A^{\otimes m}$ for some $0\le m\le n$. For $m>0$, the tensor of the $m$ copies of $E_{11}$ has corner $k$, so this prime factor has minimal right and left ideals and is bounded on both sides. The case $m=0$ is the field. Thus the tensor algebra is fully right and fully left bounded. The tensor algebra is the directed union of tensor powers of finite-dimensional subalgebras $k1+M_d(k)\cong k\times M_d(k)$, all finite-dimensional semisimple. It is consequently regular. Since its two-sided ideal lattice is finite, Theorem~\ref{thm:idempsemi} gives both semi-Artinian conditions. The nonzero orthogonal diagonal idempotents in the first tensor factor rule out either Noetherian condition.
\end{proof}

\subsection{Classification in the fixed ring}

For the invariant algebra we use the following additional hypothesis:
\begin{equation}\label{eq:tf}
\begin{gathered}
\text{There is }0\ne h\in I\text{ such that } A \text{ is torsion-free as a left }k[t]\text{-module},\\
\text{where }t\cdot a=ha.
\end{gathered}
\end{equation}
Equivalently, $q(h)a\ne0$ whenever $0\ne q\in k[t]$ and $0\ne a\in A$. This holds if $A$ is a domain: any $0\ne h\in I$ is transcendental over $k$, since applying $\epsilon$ to a polynomial relation of least degree gives zero constant term, and cancellation of $h$ gives a smaller relation. The domain hypothesis then gives \eqref{eq:tf}. The module formulation, rather than the domain hypothesis, is important under extension of the ground field.

\begin{theorem}\label{thm:general}
Let $n\ge1$, assume \eqref{eq:tf}, and suppose that $n!$ is invertible in $k$ (equivalently, $\operatorname{char}k=0$ or $\operatorname{char}k>n$). Then the complete ideal lattice of $S_n(A)$ is
\[
 0=P_{n,n+1}\subsetneq P_{n,n}\subsetneq\cdots
 \subsetneq P_{n,1}\subsetneq P_{n,0}=S_n(A).
\]
For $1\le r\le n+1$ there are natural isomorphisms
\[
 S_n(A)/P_{n,r}\cong S_{r-1}(A),
 \qquad P_{n,r}P_{n,s}=P_{n,\max(r,s)}\quad(0\le r,s\le n+1).
\]
Thus $S_n(A)$ is fully prime with exactly $n$ nonzero proper ideals. If $T_n$ is a domain, every proper ideal is completely prime. Moreover, for any fixed $0\ne h\in I$, writing $h_j$ for its copy in the $j$th factor,
\[
 a_{n,r}=\sum_{|J|=r}\prod_{j\in J}h_j,
 \qquad
 P_{n,r}=S_n(A)a_{n,r}S_n(A)\qquad(1\le r\le n).
\]
Each $a_{n,r}$ is a nonunit, and is regular if $T_n$ is a domain. In particular, the conclusion holds whenever $A$ is a domain, without assuming that $T_n$ is a domain or that either algebra is Noetherian.
\end{theorem}

The isomorphisms are induced by applying $\epsilon$ to the last $n-r+1$ factors. We first determine the least nonzero ideal of the fixed ring.
\begin{lemma}\label{lem:min}
The ideal $P_{n,n}=H_n^{\Sym_n}$ is nonzero and is contained in every nonzero ideal of $S_n$. It is simple as an $S_n$-bimodule.
\end{lemma}
\begin{proof}
Write $G=\Sym_n$, $T=T_n$, $H=H_n$, and form the skew group ring $U=T\rtimes G$ (with multiplication $gt=g(t)g$). Let $e=|G|^{-1}\sum_{g\in G}g$. The map
\[
 S_n\longrightarrow eUe,\qquad s\longmapsto se
\]
is the standard fixed-ring corner isomorphism (cf. \cite[Section~3]{WL} with the subgroup equal to the whole group): it is multiplicative and injective by the direct sum decomposition of $U$, and averaging gives $ete=(|G|^{-1}\sum_g g(t))e$ and $ege=e$. Under this identification, $H^G$ corresponds to $eMe$ for the ideal $M=\bigoplus_{g\in G}Hg$ of $U$.

As a $T$-bimodule each $Hg$ is simple by Lemma~\ref{lem:tensor}, its right action being twisted by $g$. These simple bimodules are pairwise nonisomorphic. Choose $h\in I$ satisfying \eqref{eq:tf}.

Put $p=h^{\otimes n}\in H$ and let $h_i$ denote $h$ in position $i$. Suppose that $g\ne g'$ and that a $T$-bimodule isomorphism $Hg\to Hg'$ sends $pg$ to $zg'$ with $0\ne z\in H$. Since $h_i(pg)=(pg)h_{g^{-1}(i)}$, bilinearity gives
\[
 h_i z=z h_{g'g^{-1}(i)}.
\]
Choose $i$ such that $j=g'g^{-1}(i)\ne i$. Split off the $i$th tensor factor and write $z=\sum_{\ell=1}^m b_\ell\otimes c_\ell$, where both families are linearly independent over $k$ (take a tensor-rank-minimal expression). Multiplication on the right by $h_j$ acts only on the remaining factors. If $E=\operatorname{span}_k\{b_1,\ldots,b_m\}$, the displayed equation, composed with the quotient map $A\to A/E$ in factor $i$, gives
\[
 \sum_{\ell=1}^m (hb_\ell+E)\otimes c_\ell=0.
\]
Independence of the $c_\ell$ shows that $hE\subseteq E$. Left multiplication by $h$ on the nonzero finite-dimensional space $E$ is annihilated by a nonzero polynomial $q\in k[t]$. Hence $q(h)b_1=0$, contradicting \eqref{eq:tf}. This rules out the isomorphism. (For $n=1$ there are no distinct twists.)

A submodule of a finite direct sum of pairwise nonisomorphic simple modules is a direct sum of some of its indicated summands. Thus any nonzero $U$-subbimodule of $M$, as a $T$-bimodule, contains one $Hg$. Right multiplication by the group elements permutes the summands transitively, so it contains all of $M$. Hence $M$ is a simple $U$-bimodule.

The corner $eMe$ is nonzero, since $p\in H^G$ is nonzero. It is a simple $eUe$-bimodule: if $N$ is a nonzero subbimodule, then $UNU=M$, and $eUNUe=(eUe)N(eUe)=N$, giving $N=eMe$. This proves simplicity of $H^G$.

To see that it is contained in every nonzero ideal, note that every nonzero $x=\sum_g t_g g\in U$ satisfies $xM\ne0$: for $t_g\ne0$, faithfulness of the left action on $H$ from Lemma~\ref{lem:tensor} provides $h'\in H$ with $t_g g(h')\ne0$. Since $eMe\ne0$ and $M$ is a simple bimodule, $M=U(eMe)U$. For $0\ne x\in eUe$, if $x(eMe)=0$, then $xU(eMe)U=x(eUe)(eMe)U=0$, contradicting $xM\ne0$. Thus every nonzero ideal of $eUe$ has nonzero product with $eMe$ and contains it by simplicity. Taking a nonzero $x\in eMe$ in the preceding argument gives $(eMe)^2\ne0$. The product of any two nonzero ideals contains this square, so $eUe$ is prime. These arguments do not require $T$ itself to be a domain.
\end{proof}

\begin{lemma}\label{lem:eval}
Let $0\leq m<n$. Evaluation of the last $n-m$ factors by the quotient homomorphism $\epsilon:A\to A/I=k$ restricts to a surjective homomorphism
\[
 \rho_{n,m}:S_n(A)\longrightarrow S_m(A)
\]
with kernel $P_{n,m+1}$. We also set $\rho_{n,n}=\operatorname{id}_{S_n(A)}$.
\end{lemma}
\begin{proof}
By the augmentation hypothesis, $A=k1\oplus I$ as a vector space. Hence $T_n$ is the direct sum of subspaces $V_J$, indexed by subsets $J\subseteq\{1,\ldots,n\}$, where the factors in $J$ are $I$ and the remaining ones are $k1$. The subgroup preserving $J$ acts on $V_J$ by permuting the $|J|$ copies of $I$. Thus an invariant element supported on subsets of cardinality $r$ is uniquely specified by an element of $(I^{\otimes r})^{\Sym_r}$, placed in every $r$-element subset using the canonical order of the positions. Here $r=0$ means a scalar.

Evaluation on the last $n-m$ factors kills precisely the summands whose index set meets those factors, and identifies each of the remaining summands with the corresponding summand for $m$ factors. For $r\leq m$ the invariant component specified by any element of $(I^{\otimes r})^{\Sym_r}$ maps onto the component specified by the same element for $m$ factors. For $r>m$ its entire image is zero. This proves surjectivity and identifies the kernel as the invariant part of $\bigoplus_{|J|\geq m+1}V_J$. Since $F_{n,r}=\bigoplus_{|J|\geq r}V_J$ by expansion of $A=k1\oplus I$, the kernel is $P_{n,m+1}$.
\end{proof}

\begin{proof}[Proof of Theorem~\ref{thm:general}]
For $n=0$, $S_0=k$ has only $0$ and $S_0$. Assume the result for $n-1$. Lemma~\ref{lem:min} says that every nonzero ideal of $S_n$ contains $P_{n,n}$. Lemma~\ref{lem:eval} identifies $S_n/P_{n,n}$ with $S_{n-1}$. By the ideal correspondence, every nonzero ideal is the inverse image of one of the ideals of $S_{n-1}$. The maps satisfy $\rho_{n-1,m}\rho_{n,n-1}=\rho_{n,m}$, so Lemma~\ref{lem:eval} gives exactly the asserted ideals $P_{n,r}$, and the quotients $S_n/P_{n,r}\cong S_{r-1}$ for $1\leq r\leq n$. The inclusion of $0$ is strict by Lemma~\ref{lem:min}; the remaining inclusions are strict by the induction hypothesis. The quotient by $P_{n,n+1}=0$ is $S_n$ itself. Each quotient is prime by Lemma~\ref{lem:min} (for $S_0$ use the field). If $T_n$ is a domain, every smaller tensor power and hence every such quotient is a domain. The product formula follows because if $J\subseteq K$ are ideals with $JK\subsetneq J$, the prime ideal $JK$ contains $JK$ but contains neither $J$ nor $K$, a contradiction. Finally, the summands of $a_{n,r}$ belong to distinct spaces $V_J$ with $|J|=r$ and are nonzero pure tensors. Thus $a_{n,r}\in P_{n,r}\setminus P_{n,r+1}$. The chain now shows that $a_{n,r}$ generates $P_{n,r}$ as a two-sided ideal. It is a nonunit by properness of $P_{n,r}$, and is regular if $T_n$ is a domain.
\end{proof}

\subsection{Extension of the ground field}

\begin{theorem}\label{thm:basechange}
Assume (1)--(2) at the beginning of Section~\ref{sec:general} and let $L/k$ be any field extension. Write $A_L=L\otimes_k A$ and $I_L=L\otimes_k I$.
\begin{enumerate}
\item $A_L$ is prime, its only ideals are $0,I_L,A_L$, and
$\End_{A_L\text{-}A_L}(I_L)=L$. For every $n\ge1$, extension of ideals
induces an isomorphism of ideal lattices
\[
\operatorname{Id}(T_n)\longrightarrow\operatorname{Id}(L\otimes_k T_n),
\qquad J\longmapsto L\otimes_k J .
\]
Here $\operatorname{Id}$ denotes the two-sided ideal lattice; the isomorphism preserves products and carries the prime ideals bijectively onto the prime ideals.
\item If \eqref{eq:tf} holds and $n!$ is invertible in $k$, then $A_L$ also satisfies \eqref{eq:tf} over $L$. In this case the canonical isomorphism
\[
 L\otimes_k S_n(A)\cong (A_L^{\otimes_L n})^{\Sym_n}
\]
identifies the entire ideal lattice with the chain
$L\otimes_k P_{n,r}$ ($0\le r\le n+1$).
The products, the two-sided generators $1\otimes a_{n,r}$ and the factor maps of Theorem~\ref{thm:general} are preserved; in particular the factor by $L\otimes_k P_{n,r}$ is $L\otimes_k S_{r-1}(A)$ for $1\le r\le n+1$.
Thus $L\otimes_k S_n(A)$ is fully prime for every $L/k$.
\end{enumerate}
In (2), it suffices that $A$ be a domain over $k$; no domain assumption on $A_L$ or its tensor powers is needed.
\end{theorem}
\begin{proof}
By the Jacobson density theorem, the action of $A\otimes A^{\op}$ on $I$ can send any finite $k$-linearly independent family in $I$ to arbitrary prescribed vectors in $I$. This action extends to $A_L\otimes_L A_L^{\op}$. For a nonzero element $\sum_i\lambda_i\otimes v_i$ of $I_L$, take the $v_i$ independent over $k$ with $\lambda_1\ne0$. Applying an operator that sends $v_1$ to any $v\in I$ and the other $v_i$ to zero, then multiplying by $\lambda_1^{-1}$, gives $1\otimes v$. Hence $I_L$ is a simple $A_L$-bimodule. If $f$ is a bimodule endomorphism of $I_L$, fix $0\ne v\in I$ and express $f(1\otimes v)$ in the $L$-span of an independent family from $I$ including $v$. A density operator fixing $v$ and killing the other members gives $f(1\otimes v)=\lambda\otimes v$. Operators sending $v$ to arbitrary elements of $I$ show that $f=\lambda\operatorname{id}$. This proves the scalar-endomorphism assertion.

The left and right actions of $A_L$ on $I_L$ are faithful. For example, write $0\ne a\in A_L$ as $\sum_i\mu_i\otimes a_i$ with the $\mu_i$ independent over $k$ and $a_1\ne0$. Since the left action of $A$ on $I$ is faithful, choose $v\in I$ with $a_1v\ne0$. Independence gives $a(1\otimes v)\ne0$; the right-hand argument is identical. Thus every nonzero ideal of $A_L$ has nonzero product with $I_L$ and contains it by simplicity. Since $I_L^2=I_L\ne0$ and $A_L/I_L\cong L$, the algebra has exactly the three stated ideals and is prime. Theorem~\ref{thm:tensorlattice} over $L$ now gives (1): the tensor-power subspaces $V_J$ and $E_J$, their sums and the augmentation projections become precisely the corresponding subspaces and projections over $L$. In particular the extended ideals are distinct and exhaust all ideals.

For (2), view $A$ as a left $k[t]$-module via $h$ in \eqref{eq:tf}. It is the directed union of its finitely generated $k[t]$-submodules, each free because $k[t]$ is a PID and $A$ is torsion-free. Field extension preserves inclusions, and each such free submodule becomes free over $L[t]$ under scalar extension, with $t$ acting by $1\otimes h$. Thus $A_L$ is a union of free $L[t]$-submodules and is torsion-free over $L[t]$. Equivalently, no nonzero polynomial in $L[t]$ evaluated at $1\otimes h$ annihilates a nonzero element on the left. This proves \eqref{eq:tf} after extension without requiring $A_L$ to be a domain.

The canonical isomorphism $L\otimes T_n\cong A_L^{\otimes_L n}$ commutes with permutations, and the averaging projection commutes with extension of scalars. Consequently its invariant subspace, and the invariant subspaces of the ideals $F_{n,r}$, identify with the scalar extensions of $S_n(A)$ and $P_{n,r}$. Applying Theorem~\ref{thm:general} over $L$ proves the full ideal classification. The product and generator formulas and the augmentation evaluations are compatible with extension of scalars; exactness also gives the indicated quotients.
\end{proof}

The assertion in (1) that $A_L$ has only three ideals also follows from the elementary-tensor criterion recalled in \cite[Theorem~3.11]{Gogic}: the extended centroid of $A$ is $k$, and each nonzero ideal of $A_L$ therefore contains a nonzero elementary tensor and hence contains $I_L$. The density argument also gives the bimodule endomorphism assertion. The scalar-extension isomorphism for the fixed ring in (2) is a standard fact (cf. \cite[Section~3 and Proposition~8.1]{WL}, with the subgroup equal to the whole group). The additional conclusion is the classification of \emph{all} ideals of the invariant algebra after every field extension, including their products, generators and factor maps. In particular, the result does not require a geometrically integral associated graded algebra. To ensure that all proper ideals of the fixed algebra are completely prime, it is sufficient that the relevant tensor power over $L$ be a domain.

\begin{example}\label{ex:infiniteweyl}
Let $k$ have characteristic zero, let $D$ be the Weyl algebra on countably many pairs $x_i,\partial_i$ ($i\ge1$), and fix $m\ge1$. Put $B=M_m(D)$, $y=x_1 1_B$, $I=By$ and $A=k1_B+I$. For every $n\ge1$, $S_n(A)$ is fully prime with exactly $n$ nonzero proper ideals; all extend to the full ideal lattice after every field extension. These algebras are neither right nor left Noetherian and are not affine. If $m=1$, the fixed algebras and all their nonzero factors are domains over every extension field; if $m\ge2$, the fixed algebras have zero divisors.
\end{example}
\begin{proof}
The algebra $D$ is the increasing union of the finite Weyl algebras $D_j$, each a simple domain with center $k$. Thus $D$ is a simple domain with center $k$ (a nonzero ideal meets some $D_j$ nontrivially and contains $1$). It follows that $B$ is simple with center $k1_B$. The element $y$ is regular and $By$ is a proper left ideal: the Weyl monomial basis with the $x_i$ placed to the right of the $\partial_i$ shows that $1\notin D x_1$. In particular $A=k1_B\oplus I$, and $I$ is an ideal of $A$. For any nonzero ideal $J$ of $A$, the nonzero two-sided ideal $IJB$ of $B$ is $B$ (regularity of $y$ ensures $yJ\ne0$). Hence $IJI=(IJB)y=I\subseteq J$, proving the three-ideal condition and $I^2=I$. These facts imply that $A$ is prime.

Let $f\in\End_{A\text{-}A}(I)$ and write $f(y)=by$ with $b\in B$. From $f(y^2)=f(y)y=yf(y)$ and cancellation it follows that $by=yb$. For $c\in B$,
$yf(cy)=f(ycy)=f(y)cy=y bcy$, so $f(cy)=bcy$. Applying left $A$-linearity to $(cy)y$ gives $bcy^2=cby^2$, hence $bc=cb$. Thus $b\in k1_B$ and the endomorphism ring is $k$. Every nonzero polynomial in $y$ is a regular scalar matrix over $D$, so \eqref{eq:tf} holds. Theorems~\ref{thm:general} and \ref{thm:basechange} apply.

For $j\ge1$ the left ideals $L_j=(\sum_{i=2}^{j+1} Bx_i)y$ of $A$ and the right ideals $U_j=(\sum_{i=2}^{j+1}x_iB)\cap By$ of $A$ are strictly increasing. For $L_j$, the Weyl monomial basis with the $x_i$ on the right, followed by cancellation of $y$, shows $x_{j+2}y\notin L_j$; placing the $x_i$ on the left shows $x_{j+2}y\notin U_j$. This element belongs to both next terms. Here $x_i$ denotes the scalar matrix for $x_i\in D$. Also any finite set of elements of $A$ lies in $M_m(D_j)$ for some $j$, whereas $x_{j+1}y$ lies outside it. Hence $A$ is not affine. Since $S_n(A)/P_{n,2}\cong A$ (including $n=1$), the same failures hold for $S_n(A)$.
For $m=1$, tensor powers of $A_L$ embed in tensor powers of the infinite Weyl algebra over $L$, Weyl domains on disjoint sets of variables. All proper ideals of $S_n(A_L)$ are then completely prime. For $m\ge2$, the nonzero elements $(yE_{11})^{\otimes n}$ and $(yE_{22})^{\otimes n}$ are invariant and have zero product.
\end{proof}

The example shows that the torsion-free condition in Theorem~\ref{thm:general} genuinely includes algebras with zero divisors. The non-Noetherian cases also lie outside the affine filtered theorem below. The use of simple Weyl algebras and one-sided ideals to produce three-ideal algebras is classical (cf. \cite{blair,Hirano}); our point is the uniform classification for the symmetric fixed rings and its persistence over arbitrary extension fields.

\begin{example}\label{ex:quaternion}
There is a domain $A$ satisfying (1)--(2) for which $\mathbb C\otimes_{\mathbb R} A$ has zero divisors, but all the conclusions of Theorem~\ref{thm:basechange} hold over $k=\mathbb R$.
\end{example}
\begin{proof}
Let $\mathbb H$ denote the real quaternion division algebra, and put $B=\mathbb H\otimes_{\mathbb R} A_1(\mathbb R)$, where $A_1(\mathbb R)$ is the first Weyl algebra with generators $x,\partial$. Set $y=x$, $I=By$, $A=\mathbb R1+I$. The Weyl monomial basis over $\mathbb H$ gives a filtration with associated graded ring $\mathbb H[X,Y]$ in central variables, a domain. The standard commutator argument shows that $B$ is simple: a nonzero element of least total degree in a nonzero ideal commutes with $x,\partial$. In the Weyl monomial basis these commutators differentiate the exponents, up to sign; characteristic zero therefore implies that the element belongs to $\mathbb H$ and is invertible. The same commutators, followed by commutation with $\mathbb H$, show that the center is $\mathbb R$. The monomial basis gives $1\notin By$. The proof of Example~\ref{ex:infiniteweyl} that $A$ has the three ideals and scalar bimodule endomorphisms of $I$ applies verbatim: it used only simplicity of $B$, its center being the ground field, and the fact that $y$ is regular with $By$ proper. Here $A$ is a domain. Over $\mathbb C$, the quaternion algebra splits as $M_2(\mathbb C)$, so
\[
 A_{\mathbb C}\cong \mathbb C1+M_2(A_1(\mathbb C))x .
\]
The elements $xE_{11}$ and $xE_{22}$ have zero product. Their pure tensor powers give nonzero elements with zero product in all the symmetric fixed algebras over $\mathbb C$. Nevertheless these rings are fully prime and have exactly the extended ideals by Theorem~\ref{thm:basechange}. This exhibits why that theorem cannot replace its prime-ideal conclusions by completely prime ones without further hypotheses.
\end{proof}

\section{Filtered constructions and modules}\label{sec:filtered}

The general ideal classifications require no filtration. We now use standard filtered-ring arguments to obtain affine examples, growth estimates and completely prime ideals after every field extension.

\begin{theorem}\label{thm:filtered}
Assume (1)--(2) in Section~\ref{sec:general}. Suppose $A$ has an exhaustive, locally finite nonnegative integer filtration with $A_{\le0}=k$, for which $D=\gr A$ is a commutative affine geometrically integral $k$-algebra of Krull dimension $d$. Fix any $n\ge1$ for which $n!$ is invertible in $k$. Then:
\begin{enumerate}
\item All the conclusions of Theorems~\ref{thm:tensorlattice}, \ref{thm:general} and \ref{thm:basechange} hold. The induced filtration of $S_n(A)$ has
\[
 \gr S_n(A)=(D^{\otimes n})^{\Sym_n},\qquad
 \GKdim S_n(A)=nd.
\]
In particular $S_n(A)$ is affine and right and left Noetherian.
\item $S_n(A)$ is strongly right and left Noetherian: $B\otimes_k S_n(A)$ is right and left Noetherian for every commutative Noetherian $k$-algebra $B$.
\item For every extension field $L/k$, the ideal lattice of $L\otimes_k S_n(A)$ consists exactly of the extended ideals $L\otimes_k P_{n,r}$, with the corresponding factor rings $L\otimes_k S_{r-1}(A)$. All proper ideals remain completely prime. The corresponding ideal lattice of $L\otimes_k T_n$ is likewise obtained by extending all ideals of $T_n$.
\end{enumerate}
\end{theorem}
\begin{proof}
Geometric integrality means here that $D\otimes_k L$ is a domain for every field extension $L/k$. Products of geometrically integral affine algebras are geometrically integral: for two such algebras, after extension to any field, their tensor product embeds by flatness into the tensor product of the first algebra with the fraction field of the second, a domain. Induction gives the assertion for any finite number of factors. The tensor product filtration has associated graded algebra $D^{\otimes n}$, so $T_n$ is a domain and Theorem~\ref{thm:general} applies. Noether normalization of $D$ over a polynomial subalgebra on $d$ variables and tensoring its finite integral extension $n$ times gives $\dim D^{\otimes n}=nd$.

Averaging over $\Sym_n$ commutes with passage to associated graded spaces, since invariant homogeneous classes have invariant lifts. This proves the displayed description. For a finite group acting on a commutative affine algebra, the algebra is integral over its invariant subring, and the latter is affine: take the coefficients of the orbit polynomials of finitely many algebra generators to form a finitely generated invariant subalgebra over which the full algebra is finite. Its invariant subring is a finite module over that Noetherian subalgebra. Thus $\gr S_n(A)$ is a commutative affine domain of dimension $nd$. Lifting homogeneous algebra generators and, separately, homogeneous generators of graded ideals shows by induction on filtered degree that the algebra is affine and Noetherian on both sides. The word filtration in a lifted finite set of positive-degree generators is comparable to the given filtration: words of length $q$ have filtered degree at most $D_0 q$, where $D_0$ is the largest generator degree, while the filtered piece of degree $q$ is spanned by words of length at most $q$. The standard Hilbert growth formula for finitely generated commutative graded algebras gives $\GKdim S_n(A)=nd$.

For (2), place $B$ in degree zero. The associated graded algebra of $B\otimes S_n(A)$ is $B\otimes\gr S_n(A)$, a commutative finitely generated $B$-algebra, hence Noetherian. The filtered-ring argument again gives both Noetherian conditions. The same argument with $D^{\otimes n}$ in place of its invariants proves that $T_n$ is affine and strongly Noetherian on both sides as well.

For (3), Theorem~\ref{thm:basechange} gives both ideal classifications. Over every field extension $L/k$ the same tensor filtration has associated graded algebra $(D\otimes_k L)^{\otimes_L n}$, a domain by geometric integrality. All smaller tensor powers over $L$, and hence their invariant subrings, are domains as well. The factor descriptions in Theorems~\ref{thm:tensorlattice} and \ref{thm:general} now show that all prime ideals in the tensor algebra and all proper ideals in the fixed algebra are completely prime.
\end{proof}

\begin{proposition}\label{prop:generalmodule}
In Theorem~\ref{thm:general}, suppose $A$ has a faithful simple left module $M$ with $\End_A(M)=k$. Then $(M^{\otimes n})^{\Sym_n}$ is a faithful simple left $S_n(A)$-module with endomorphism ring $k$. There is a corresponding right-module statement.
\end{proposition}
\begin{proof}
By density and the tensor argument of Lemma~\ref{lem:tensor}, $V=M^{\otimes n}$ is simple over $T_n$. Its endomorphism ring is $k$: for $m\ne0$ in $M$, let $w=m^{\otimes n}$. The image of $w$ under any endomorphism belongs to a finite tensor product of finite-dimensional spaces containing $m$. In each space choose a basis including $m$; density supplies an operator from $A$ fixing $m$ and killing the other basis vectors. Applying their tensor product to the image of $w$ shows that it is a scalar multiple of $w$, and simplicity shows that the endomorphism is scalar.

Permutations extend the $T_n$-action to $U=T_n\rtimes\Sym_n$, and $V$ is simple over $U$. The averaging idempotent $e$ has $eV\ne0$, since $w\in eV$. Each nonzero $w'\in eV$ generates $V$ over $U$, and thus generates $eV$ over $eUe\cong S_n(A)$. Also $h^{\otimes n}\in P_{n,n}$ acts nontrivially on some $m'^{\otimes n}$, since $M$ is faithful and $0\ne h\in I$. Hence no nonzero ideal of $S_n(A)$ annihilates $eV$.

To check the endomorphism ring of $eV$, let $f\in\End_{eUe}(eV)$. Since $V=UeV$, define a $U$-linear extension by sending $\sum_i u_i w_i$ to $\sum_i u_i f(w_i)$ for $w_i\in eV$. This is well defined: if the input is zero, applying $ev$ to the proposed output for every $v\in U$ gives $f(\sum_i evu_i w_i)=0$. A nonzero output would generate $V$ and hence have some such nonzero image because $eV\ne0$. The extension is therefore defined, and it is scalar because $\End_U(V)\subseteq\End_{T_n}(V)=k$. Restriction proves the assertion. The right-module statement follows by passing to the opposite algebra.
\end{proof}

\section{Application to a rank-one generalized Weyl algebra}\label{sec:rank}

In this section $k$ has characteristic zero. Let $A_1(k)=k\langle x,\partial\mid\partial x-x\partial=1\rangle$ and set
\[
 u=x,\quad h=x\partial,\quad v=x\partial^2,
 \qquad C=k\langle u,h,v\rangle\subseteq A_1(k).
\]
\begin{lemma}\label{lem:C}
The algebra $C$ is a right and left Noetherian domain, and its only ideals are $0$, $I=ChC$, and $C$. Moreover, $C/I\cong k$, $I$ is simple as a $C$-bimodule, and
\[
 \End_{C\text{-}C}(I)=k.
\]
\end{lemma}
\begin{proof}
Computation in $A_1(k)$ gives
\begin{equation}\label{eq:relations}
 [h,u]=u,\quad [h,v]=-v,\quad
 uv=h(h-1),\qquad vu=h(h+1).
\end{equation}
These relations give the normal forms
\begin{equation}\label{eq:normal}
 C=k[h]\oplus\bigoplus_{j\geq1}u^jk[h]
              \oplus\bigoplus_{j\geq1}v^jk[h].
\end{equation}
Indeed, the relations move $h$ past $u,v$ and eliminate neighboring $u,v$ or $v,u$. The displayed summands are linearly independent: they have distinct eigenvalues for $\operatorname{ad}h$, and within each summand independence follows from cancellation in the Weyl domain and the transcendence of $h$ over $k$. The latter follows from the action of $h$ on $k[x]$, where its eigenvalues on $x^m$ are the distinct integers $m\geq0$. Thus \eqref{eq:relations} also give a presentation of $C$, the generalized Weyl algebra (cf. \cite{Bavula}) with base $k[h]$, shift $h\mapsto h-1$, and parameter $h(h+1)$ in the convention $vu=a$, $uv=\tau(a)$.

The filtration assigning degree one to $u,h,v$ has commutative associated graded algebra, because the commutators in \eqref{eq:relations} have degree at most one. In fact, by the normal forms, its associated graded algebra is
\begin{equation}\label{eq:grad}
 \gr C\cong k[U,H,V]/(UV-H^2).
\end{equation}
The relations reduce all words without increasing length, and the resulting normal-form monomials of degree at most $d$ are a basis of the $d$th filtered piece. The same monomials form the corresponding basis of the commutative quotient in \eqref{eq:grad}. The substitution $U\mapsto s^2$, $H\mapsto st$, $V\mapsto t^2$ embeds this quotient into $k[s,t]$ (normal-form monomials have distinct images); the same argument over any extension field proves geometric integrality. It is finite integral over $k[U,V]$ and has dimension two. The filtered-ring theorem gives both Noetherian conditions for $C$; it is a domain as a subring of $A_1(k)$.

Let $L$ be a nonzero ideal of $C$. Since $L$ is stable under $\operatorname{ad}h$, interpolation in the finitely many eigenvalues of an element of $L$ shows that $L$ contains a nonzero homogeneous element of \eqref{eq:normal}. Multiplying by a suitable power of $u$ or $v$ puts a nonzero element in $L\cap k[h]$. Write $L\cap k[h]=p(h)k[h]$, with $p$ monic. Applying $u$ on the left and $v$ on the right, and then reversing these roles, gives the divisibilities
\[
 p(h)\mid h(h-1)p(h-1),\qquad
 p(h)\mid h(h+1)p(h+1).
\]
Consider roots in an algebraic closure of $k$. A root not in the embedded copy of $\Z$ would propagate indefinitely by translation (none of its integer translates can be $0$, $1$, or $-1$); a positive integer root propagates upwards using the second divisibility, and a negative integer root propagates downwards using the first. Thus the only possible root is $0$. The first divisibility bounds its multiplicity by one because $p(-1)\ne0$. Consequently $p=1$ or $p=h$.

The standard one-ideal example of Blair and Tsutsui \cite[Theorem~4.6]{blair}, revisited in \cite[Example~1]{onesided}, is $k+xA_1(k)$. Our finitely presented algebra $C$ lies in that ring, and its explicit presentation is essential for the filtration used here. The ideal $I=ChC$ is proper: $C\subseteq k+xA_1(k)$ and $xA_1(k)$ is a proper two-sided ideal of the latter ring. The commutator relations imply $u,v\in I$, so $C/I\cong k$, and $I\cap k[h]=hk[h]$. If $p=1$ then $L=C$; if $p=h$ then $I\subseteq L$, hence $L=I$ or $C$, the latter excluded by $p=h$. This proves the ideal classification, including simplicity of $I$ as a bimodule.

Finally, for $f\in\End_{C\text{-}C}(I)$, $f(h)$ commutes with $h$ and belongs to $I$. Therefore $f(h)=hq(h)$ for a polynomial $q\in k[h]$. Since $u=hu-uh$,
\[
 f(u)=\big(hq(h)-(h-1)q(h-1)\big)u.
\]
Bilinearity gives $hf(u)=f(h)u$; substituting and cancelling nonzero factors in the domain shows $q(h)=q(h-1)$. In characteristic zero, $q$ is constant. Because $I=ChC$, $f$ is multiplication by that constant. Conversely all scalars act as bimodule endomorphisms.
\end{proof}

\begin{theorem}\label{thm:affine}
Put $S_n=S_n(C)$. For each $n\ge1$, $S_n$ is an affine strongly right and left Noetherian fully prime domain of Gelfand--Kirillov dimension $2n$. Its nonzero proper ideals are exactly the $n$ ideals
\[
 P_{n,r}=S_na_{n,r}S_n,\qquad
 a_{n,r}=\sum_{|J|=r}\prod_{j\in J} h_j\quad(1\le r\le n).
\]
They form the strict chain of Theorem~\ref{thm:general}, and $S_n/P_{n,r}\cong S_{r-1}$ for $1\le r\le n+1$. The entire ideal lattice and the property that all proper ideals are completely prime persist under arbitrary field extensions.
\end{theorem}
\begin{proof}
Lemma~\ref{lem:C} supplies the hypotheses of Theorems~\ref{thm:general} and \ref{thm:filtered}; take $d=2$ there.
\end{proof}

\subsection{Identification with known algebras and comparison with prior work}
Ideal chains for affine fully prime domains over $\mathbb C$ are implicit in Losev's classification of ideals of type-$A$ rational Cherednik algebras at nonsimple parameters \cite[Theorem~5.8.1 and its proof]{Losev}: at positive parameter $1/2$ the spherical idempotent is full by the type-$A$ criterion \cite{BEG}, and the spherical algebra for $\Sym_{2n}$ has $n$ nonzero proper ideals with the same idempotent products by Morita equivalence. Its associated graded algebra is a commutative affine domain by the PBW theorem \cite{EG}. In Step~3 of the proof of his theorem, Losev also classifies the symmetric-group-stable ideals of the tensor powers of the relevant slice algebra and establishes their product formula. These results provide substantial antecedents, and we do not claim either the existence of such finite chains over $\mathbb C$ or the underlying algebras as new. The classification of group-stable ideals in a tensor product, however, does not in itself classify all ideals of its fixed ring. Theorems~\ref{thm:tensorlattice} and \ref{thm:general} give the respective complete ideal classifications for general augmented algebras under the stated hypotheses, without requiring a Cherednik-algebra structure. In particular, the fixed-ring theorem determines all ideals of the invariant algebra itself, with explicit quotient homomorphisms and generators; Theorem~\ref{thm:basechange} further establishes preservation of these classifications under arbitrary field extensions. Fixed rings of generalized Weyl algebras appear also in \cite{FSinvariants,GR,Schwarz} (in particular \cite[Propositions~7.5--7.7]{Schwarz}).

The relations \eqref{eq:relations} identify $C$ with the central quotient $U(\mathfrak{sl}_2(k))/(\Omega)$: take the usual generators $E=u$, $F=-v$, $H=2h$, with Casimir $\Omega=H^2+2H+4FE$. The defining relations of the quotient imply precisely \eqref{eq:relations} and conversely, so the presentations give inverse maps. In particular, this rank-one algebra and its ideal classification should be regarded as known rank-one structure; the direct proof prepares the hypotheses for the general theorem.

For completeness we record a further identification, which is useful in comparing the construction with prior work over $\mathbb C$. In fact it works over any characteristic-zero field. Let $H$ now denote the rank-one rational Cherednik algebra generated by $X,Y,s$ with
\[
 s^2=1,\qquad sX=-Xs,\qquad sY=-Ys,\qquad [Y,X]=1-s.
\]
This is the parameter $c=1/2$ in the convention $[Y,X]=1-2cs$. Let $e_0=(1+s)/2$. The polynomial representation on $k[z]$ is given by $X=z$, $s f(z)=f(-z)$ and
\[
 Y=\frac{d}{dz}-\frac{1}{2z}(1-s).
\]
The formula preserves polynomials and satisfies the relations. On the even polynomials, identified with $k[x]$ by $x=z^2$, the operators $X^2,XY/2,Y^2/4$ act as $u,h,v$, respectively. The spherical algebra $e_0 H e_0$ is generated by the corresponding corners: with $\deg X=\deg Y=1$ and $\deg s=0$, the PBW theorem \cite{EG} gives its associated graded algebra as $k[X,Y]^{\{\pm1\}}$, generated by the three quadratic symbols. Thus the polynomial representation maps $e_0 H e_0$ onto $C$. The PBW description and \eqref{eq:grad} give identical cumulative filtered dimensions when the three quadratic generators are assigned degree one in the corner (equivalently, use the even-degree steps of its original filtration). The surjective filtered map is surjective on each filtered piece by these generators, hence injective. This proves $e_0 H e_0\cong C$.

For the reflection group $G(2,1,n)=(\Z/2\Z)^n\rtimes\Sym_n$, take parameter $1/2$ on the sign reflections and parameter zero on the transposition-type reflections. The defining Cherednik relations then give $H^{\otimes n}\rtimes\Sym_n$: operators in distinct factors commute, and permutations act by permuting factors. The averaging idempotent of the full reflection group is the product of $e_0^{\otimes n}$ and the permutation average; these commute. Taking the first corner gives $C^{\otimes n}\rtimes\Sym_n$, and the second gives the fixed ring as in Lemma~\ref{lem:min}. Thus $S_n$ is the spherical rational Cherednik algebra for these parameters. We include the identification to delimit the novelty of the application. Theorem~\ref{thm:general} is instead a general fixed-ring theorem, with no Cherednik-algebra hypothesis; the proof and the specific quotient maps and explicit generators use only the stated augmented-domain assumptions.

\subsection{Explicit faithful simple modules}

For a right Noetherian fully prime ring with finitely many ideals, primitivity on both sides also follows from the least-nonzero-ideal argument (cf. \cite[Theorem~7]{Tsutsui2014} and \cite[Proposition~2.2]{noethcomp}): Nakayama's lemma gives zero Jacobson radical, and some simple module on each side has annihilator not containing the least nonzero ideal. Proposition~\ref{prop:generalmodule} supplies a general method. We now identify actual faithful simple modules and compute their growth in our family.

\begin{theorem}\label{thm:module}
For $n\geq1$, let
\[
 W_n=(x_1\cdots x_n)\,k[x_1,\ldots,x_n]^{\Sym_n},
\]
with the natural differential-operator action of $S_n$. Then $W_n$ is a faithful simple left $S_n$-module and $\End_{S_n}(W_n)\cong k$. The algebra $S_n$ admits an anti-involution, under which the same vector space becomes a faithful simple right module, also with endomorphism ring $k$. On either side this module has Gelfand--Kirillov dimension $n$. Consequently every proper ideal of $S_n$ is primitive on both sides.
\end{theorem}

\begin{proof}
For $M=xk[x]$, the $C$-action preserves $M$: $u$ raises exponents, $h$ acts diagonally with distinct eigenvalues, and $v x^j=j(j-1)x^{j-1}$ lowers exponents for $j\ge2$ and kills $x$. Interpolation in $h$ isolates a monomial from any nonzero vector, so these actions show that $M$ is simple. It is faithful since $h\in I$ acts nontrivially and every nonzero ideal contains $I$. An endomorphism preserves the one-dimensional eigenspace $kx$ of $h$ for eigenvalue one, and $x$ generates $M$; hence $\End_C(M)=k$. Under the natural identification $M^{\otimes n}=(x_1\cdots x_n)k[x_1,\ldots,x_n]$, Proposition~\ref{prop:generalmodule} proves that $W_n$ is faithful simple with endomorphism ring $k$.

The presentation \eqref{eq:relations} admits the $k$-linear anti-involution $\theta$ fixing $h$ and interchanging $u$ and $v$; reversing the order of multiplication preserves each defining relation. Tensoring $\theta$ in all factors gives an anti-involution of $T_n$ commuting with permutations, so it restricts to $S_n$. Define the right action on $W_n$ by $w\cdot s=\theta(s)w$. This transfers simplicity, faithfulness and the endomorphism ring to the right. 

For the growth assertion, put $w_0=x_1\cdots x_n$ and write $(S_n)_{\le d}$ for the induced degree filtration. Since each $u_i$ increases total polynomial degree by one, each $h_i$ preserves it, and each $v_i$ decreases it by one (or gives zero), we have
\[
 (S_n)_{\le d}w_0\subseteq
 w_0\, k[x_1,\ldots,x_n]^{\Sym_n}_{\le d},
\]
where the subscript on the right denotes polynomials of total degree at most $d$. Conversely every symmetric polynomial of total degree at most $d$ in the $u_i$ is an element of $(S_n)_{\le d}$ and acts by multiplication by the same polynomial in the $x_i$. Thus the inclusion is an equality. The symmetric polynomial algebra is polynomial on the elementary symmetric functions of degrees $1,\ldots,n$; its degree filtration has cumulative growth of order $d^n$. Indeed, the number of monomials with weighted degree at most $d$ is bounded above by $(d+1)^n$ and below by $(\lfloor d/n^2\rfloor+1)^n$. The induced filtration on $S_n$ is comparable to a word filtration, as established in Theorem~\ref{thm:filtered}. Hence $\GKdim({}_{S_n}W_n)=n$. The anti-involution preserves the degree filtration, so the same equality holds for the right module.

Finally, all nonzero factors are among the $S_m$ by Theorem~\ref{thm:affine}; for $m=0$ the factor is the field $k$, which is primitive on both sides. This proves the primitivity assertion for every factor.
\end{proof}

\begin{remark}
For $n\geq1$, the faithful simple module $W_n$ is infinite-dimensional over $k$, whereas $S_n/P_{n,1}\cong k$. In particular $S_n$ is not simple, and its unique maximal two-sided ideal is $P_{n,1}$. The ideal chain and the quotient maps distinguish this family from the recursive examples of Hirano: the rings here are affine, have a finite Gelfand--Kirillov dimension given explicitly by the index, and remain Noetherian on both sides. The construction is finite at each stage; no conclusion about a Noetherian domain with infinitely many ideals is asserted by taking a limit of these rings.
\end{remark}

\section{Regular generators and principal one-sided ideals}\label{sec:regular}

We now relate regular generators of two-sided ideals to principal one-sided ideals. The existence of such generators follows from Chatters and Ginn's lifting result \cite{ChattersGinn}; the additional assertion here concerns the absence of nonzero two-sided ideals in the corresponding principal one-sided ideals under the two Noetherian conditions (cf. \cite{onesided}).

\begin{proposition}\label{prop:regular}
Let $R$ be a right Noetherian fully prime ring. Then (1) holds; if $R$ is also left Noetherian, (2) and (3) hold.
\begin{enumerate}
\item Every nonzero ideal $P$ of $R$ has the form $RaR$ for some
regular element $a\in P$.
\item For every regular nonunit $a\in R$, neither $aR$ nor $Ra$
contains a nonzero two-sided ideal. Both are proper essential
one-sided ideals on the respective sides.
\item In particular, if $0\ne P=RaR\ne R$ with $a$ regular, then
$R/aR$ and $R/Ra$ are faithful right and left $R$-modules, respectively.
Moreover,
\[
 (aR)^2=aP,\qquad (Ra)^2=Pa,
\]
and there are module isomorphisms
\[
 aR/(aR)^2\cong (R/P)_R,\qquad
 Ra/(Ra)^2\cong {}_R(R/P).
\]
\end{enumerate}
\end{proposition}
\begin{proof}
Here regular means neither a left nor a right zero divisor. Since
$R$ is prime and right Noetherian, Goldie's theorem gives its
classical right quotient ring $Q\cong M_t(D)$ for a division ring
$D$; every nonzero ideal of $R$ contains a regular element.

For (1), if $P=R$ take $a=1$. Otherwise ACC on two-sided ideals and linear ordering give a largest ideal $P^-$ strictly contained in $P$. Every element of $P\setminus P^-$ generates $P$ as a two-sided ideal. If $P^-=0$, Goldie's theorem supplies a regular element of $P$. If $P^-\ne0$, take $b\in P\setminus P^-$. By the regular-element lifting result of Chatters and Ginn \cite[Lemma~2.2]{ChattersGinn}, $b+P^-$ contains a regular element $a$. (The exceptional ring $\mathbf F_2$ in that lemma has no nonzero proper ideals.) Thus $a\in P\setminus P^-$ and $P=RaR$. This part is an application of their result and requires only the right Goldie condition and ACC on two-sided ideals.

For (2), if a nonzero ideal $J$ is contained in $aR$, the proof of Theorem~\ref{thm:ordinaryacc}, applied to this $a$ and $J$, gives $a^{-1}\in R$ using ACC on principal left ideals. This contradicts the choice of $a$. Here there is no need to assume that $R$ is right bounded, since $J$ is given. The opposite-ring argument treats $Ra$. Both are proper since $a$ is a regular nonunit, and essential by Goldie's theorem (or the denominator argument in the proof of Theorem~\ref{thm:ordinaryacc}).
For (3), the annihilator of $R/aR$ is the largest two-sided ideal
contained in $aR$, and the left analogue holds for $R/Ra$.
Part (2) therefore gives faithfulness. Finally,
$(aR)^2=a(RaR)=aP$ and $(Ra)^2=(RaR)a=Pa$. Multiplication
by the regular element $a$ gives the displayed isomorphisms.
\end{proof}

In a domain, the first assertion has the simpler proof that any
element of $P\setminus P^-$ is nonzero and therefore regular.
The second assertion requires the ring to be Noetherian on the opposite side as well
as the existence of a regular element in every nonzero ideal.
In particular, a nonsimple right and left Noetherian fully prime ring is neither right nor left bounded: take a regular element of a nonzero proper ideal and use (2). Equivalently, in this class either ordinary bounded condition is equivalent to being simple Artinian (also Theorem~\ref{thm:ordinaryacc} and its opposite-ring version).

Faithfulness of $R/aR$ does not imply that a simple quotient of this cyclic module is faithful.

\subsection{Idempotent one-sided ideals and their factors}

The 2025 paper \cite[Proposition~1]{onesided} already establishes the stabilization of powers $L^2=L^m$ ($m\ge2$) for a right ideal $L$ of a fully prime ring; its Theorem~2 concerns when ideals of the form $aP$ are idempotent. These are prior results. The following consequence shows in addition that such a one-sided ideal is essential, contains no nonzero two-sided ideal, and yields a faithful cyclic quotient; it also identifies the annihilators of the successive layers, under the two-sided Noetherian hypothesis.

\begin{corollary}\label{cor:layers}
Let $R$ be right and left Noetherian and fully prime, and let $0\ne P=RaR\ne R$, with $a$ regular. For every nonzero ideal $J\subseteq P$, $aJ$ is a proper essential idempotent right ideal containing no nonzero two-sided ideal. Its cyclic quotient $R/aJ$ is faithful. For ideals $K\subsetneq J\subseteq P$,
\[
 \ann_R(aJ/aK)=K.
\]
In particular $0\subsetneq aP\subsetneq aR\subsetneq R$, and $aP=(aR)^2=(aP)^2$. The analogous assertions hold for $Ja$ on the left.
\end{corollary}
\begin{proof}
Since $J^3=J$ and $J\subseteq RaR$,
\[
 aJ=aJ^3\subseteq aJ(RaR)J=aJaJ\subseteq aJ,
\]
so $aJ$ is idempotent. It contains $acR$ for a regular $c\in J$ (Goldie's theorem). This principal right ideal is essential, and $aJ\subseteq aR$ contains no nonzero two-sided ideal by Proposition~\ref{prop:regular}. The annihilator of a cyclic quotient of $R_R$ is the largest two-sided ideal in the defining right ideal, proving faithfulness. Multiplication by $a$ identifies $aJ/aK$ with $J/K$ as right modules. In the prime ring $R/K$, the nonzero ideal $J/K$ has zero right annihilator, so the annihilator in $R$ is $K$. Regular cancellation preserves all strict inclusions, and $aR$ is proper. The left statement follows by symmetry.
\end{proof}

\begin{corollary}\label{cor:explicitgenerators}
For the algebras $S_n$ of Theorem~\ref{thm:affine}, the elements $a_{n,r}$ are regular nonunits satisfying $P_{n,r}=S_na_{n,r}S_n$. Neither $a_{n,r}S_n$ nor $S_na_{n,r}$ contains a nonzero two-sided ideal. Their squares $a_{n,r}P_{n,r}$ and $P_{n,r}a_{n,r}$ are essential idempotent one-sided ideals with the same absence of nonzero two-sided ideals. The corresponding cyclic quotients are faithful, and
\[
 \frac{a_{n,r}S_n}{(a_{n,r}S_n)^2}\cong (S_{r-1})_{S_n},
 \qquad
 \frac{S_na_{n,r}}{(S_na_{n,r})^2}\cong {}_{S_n}(S_{r-1}),
\]
where the module structures use the augmentation evaluation $\rho_{n,r-1}$.
\end{corollary}
\begin{proof}
Apply Theorem~\ref{thm:affine}, Proposition~\ref{prop:regular} and Corollary~\ref{cor:layers}.
\end{proof}

For example, $S_2$ has precisely two nonzero proper ideals:
\[
 0\subsetneq S_2(h_1h_2)S_2
  \subsetneq S_2(h_1+h_2)S_2\subsetneq S_2,
\]
with respective factor rings $C$ and $k$. The principal right
ideals $(h_1h_2)S_2$ and $(h_1+h_2)S_2$, and their left
analogues, contain no nonzero two-sided ideal. Thus the
finite-chain construction provides explicit instances of this
one-sided ideal phenomenon, rather than just an existence
assertion.

\begin{corollary}\label{cor:cyclicgrowth}
Under Theorem~\ref{thm:filtered}, let $S=S_n(A)$ and let $a\in S$ be a nonzero nonunit. Then $S/aS$ and $S/Sa$ are faithful and have Gelfand--Kirillov dimension $nd-1$ on their respective sides. In particular, in the concrete family $S_n(C)$ the dimension is $2n-1$, including for every explicit generator $a_{n,r}$.
\end{corollary}
\begin{proof}
Faithfulness follows from Proposition~\ref{prop:regular}, since $S$ is a domain. Write $A=\gr S$, a commutative affine graded domain of Krull dimension $nd$ with $A_0=k$. Let $a$ have filtered degree $s$. Because $a$ is not a unit, $s\ge1$, and its leading symbol $\sigma(a)$ is a nonzero homogeneous element of positive degree in $A$. Multiplication by $a$ increases the filtered degree of every nonzero element by exactly $s$, since $A$ is a domain. Thus, with the induced filtrations, $\gr(aS)=\sigma(a)A$ and $\gr(Sa)=A\sigma(a)$. With the quotient filtrations both associated graded cyclic modules identify with
\[
 A/(\sigma(a)).
\]
The symbol $\sigma(a)$ is a nonunit. By the principal ideal theorem and the dimension theorem for affine domains over a field, the Krull dimension of this commutative quotient is $nd-1$. The filtration on $S$ is comparable to a word filtration, and the same comparison holds for the cyclic quotient filtrations. Hilbert growth of the graded quotient therefore gives the asserted Gelfand--Kirillov dimensions.
\end{proof}

These faithful cyclic quotients need not be simple; their growth $2n-1$ in the family $S_n(C)$ differs in general from the growth $n$ of the simple modules in Theorem~\ref{thm:module}.

\section{Comparison with Kase's finite-chain factors}\label{sec:kase}

We now make precise the difference in growth between the two constructions. Write $R_K$ for Kase's domain in \cite[Theorem~1.1]{kase} and write $Q_0\supsetneq Q_1\supsetneq\cdots$ for its nonzero proper ideals (denoted $P_i$ in that paper), so as not to confuse them with the ideals $P_{n,r}$ of our construction. Put $B_n=R_K/Q_n$ for $n\ge0$. Then $B_0=\Q$ and $B_n$ has exactly $n$ nonzero proper ideals, all completely prime. Kase proves that these factor rings are Noetherian and primitive on both sides. Thus neither the number of proper ideals nor primitivity distinguishes the finite factors $B_n$ from $S_n(\Q)$. The distinction below is specific to the finite factors, not merely to the original infinite-chain domain.

For a possibly nonaffine algebra $B$ over a field, we use the extended definition of $\GKdim B$ as the supremum of the Gelfand--Kirillov dimensions of its finitely generated subalgebras. For affine algebras this agrees with the usual definition.

\begin{theorem}\label{thm:kase}
For every $n\ge1$, $B_n$ is not finitely generated as a $\Q$-algebra and $\GKdim_{\Q} B_n=\infty$. Moreover, $B_n$ is neither strongly right nor strongly left Noetherian. In particular, $B_n$ is not isomorphic to $S_n(\Q)$, and it cannot embed as a $\Q$-subalgebra of any $S_m(\Q)$.
\end{theorem}
\begin{proof}
The truncation maps in \cite[Section~4, (4.2)]{kase} identify $B_1$ with the subring
\[
 \Q+XD\subseteq D=K[X;\delta],
\]
where, in the notation of \cite[Sections~2--3]{kase},
\[
 K=\Q(t,G_{r,\ell}:r,\ell\ge0),\qquad
 \delta(t)=1,\quad \delta(G_{r,\ell})=G_{r,\ell+1}.
\]
Here $t=t_0$, $G_{r,\ell}=G^{(0)}_{r,\ell}$, $X=X_0$, and $K=K_1$ is the rational function field on the algebraically independent variables of the first block. The Ore relation is $Xf=fX+\delta(f)$ for $f\in K$. For $n\ge1$ there is a natural surjection $B_n\twoheadrightarrow B_1$, because $Q_n\subseteq Q_1$. It suffices to prove both assertions for $B_1$.

First put $A=\Q[t,G_{r,\ell}:r,\ell\ge0]$, so $K=\operatorname{Frac}A$ and $\delta(A)\subseteq A$. Suppose $B_1$ were generated by a finite set of elements. Write those elements in the left coefficient normal form $\sum_j f_jX^j$, $f_j\in K$. A nonzero $d\in A$ can be chosen to clear all the finitely many denominators. The localization $A[d^{-1}]$ is stable under $\delta$, by the quotient rule. Hence the subalgebra generated by the proposed generators lies in the Ore extension
\[
 A[d^{-1}][X;\delta]\subseteq K[X;\delta].
\]
Choose $c\in\Q$ for which $t-c$ does not divide $d$; such a $c$ exists because $d$ is a nonzero polynomial of finite degree in $t$. Since $t-c$ is prime in $A$, its inverse is not in $A[d^{-1}]$. But $B_1$ contains $X(t-c)^{-1}$, whose left coefficient normal form is
\[
 X(t-c)^{-1}=(t-c)^{-1}X-(t-c)^{-2}.
\]
Uniqueness of the normal form shows that this element does not belong to $A[d^{-1}][X;\delta]$. The contradiction proves that $B_1$ is not affine.

For the growth assertion, choose arbitrary $m\ge1$ and choose algebraically independent elements $f_1,\ldots,f_m$ of $K$ over $\Q$. Let $b_i=Xf_i\in B_1$. In the filtration of $D$ by operator degree, $\gr D=K[\xi]$, with $\xi$ the symbol of $X$. The ordered monomial $b_1^{e_1}\cdots b_m^{e_m}$ has leading symbol
\[
 f_1^{e_1}\cdots f_m^{e_m}\xi^{e_1+\cdots+e_m}.
\]
These ordered monomials are linearly independent over $\Q$: in any finite linear relation, pass to the highest operator degree, where algebraic independence of the $f_i$ makes the corresponding coefficients zero, then repeat in lower degrees. For the finite-dimensional generating space $V=\Q+\sum_i\Q b_i$ of the subalgebra they generate, this yields
\[
 \dim_{\Q} V^d\ \geq\ \binom{d+m}{m}.
\]
Its Gelfand--Kirillov dimension is at least $m$. Since $m$ is arbitrary, $\GKdim_{\Q} B_1=\infty$, as claimed. Finite generation and finite Gelfand--Kirillov dimension pass to homomorphic images, also under the extended definition. Thus the two assertions hold for every $B_n$ with $n\ge1$. The nonembedding assertion follows from monotonicity of Gelfand--Kirillov dimension on subalgebras and the equality $\GKdim S_m(\Q)=2m$.

It remains to show that these rings are neither strongly right nor strongly left Noetherian, independently of the growth argument. Take the field $L=K$ as a commutative Noetherian $\Q$-algebra of scalars and set $E=L\otimes_{\Q}K$. Enumerate the transcendence basis of $K$ over $\Q$ as $z_1,z_2,\ldots$, and put
\[
 d_i=1\otimes z_i-z_i\otimes1,\qquad
 J_m=Ed_1+\cdots+Ed_m.
\]
Then $J_m\subsetneq J_{m+1}$: map $E$ to the field
$L(y_{m+1},y_{m+2},\ldots)$, with the $y_j$ algebraically independent over $L$, using the inclusion on the first factor and the field embedding on the second which sends $z_i$ to $z_i\in L$ for $i\le m$ and $z_j$ to $y_j$ for $j>m$. This embedding exists by algebraic independence. The map kills $J_m$ but not $d_{m+1}$.

Write $D_L=L\otimes_{\Q}D=E[X;1\otimes\delta]$. Exactness of tensoring gives $L\otimes_{\Q} B_1=L+XD_L$ inside $D_L$. The differential Ore extension has both left and right coefficient normal forms (move coefficients past $X$ using the derivation relation and its reversed form). The right ideals $XJ_mD_L$ of $L+XD_L$ are strictly increasing: $J_mD_L$ consists exactly of polynomials whose left coefficients lie in $J_m$, and left multiplication by $X$ is injective by the leading coefficient in the Ore normal form. Thus $Xd_{m+1}$ lies in the next ideal but not the preceding one. On the left, the ideals
\[
 (D_L J_m)\cap XD_L
\]
of $L+XD_L$ are strictly increasing as well. Here $XD_L$ is a two-sided ideal of $L+XD_L$ and $D_LJ_m$ is a left ideal of $D_L$. Using right coefficient normal forms, $Xd_{m+1}$ belongs to the next intersection but not the preceding one. Hence $L\otimes B_1$ is Noetherian on neither side. The surjection $L\otimes B_n\twoheadrightarrow L\otimes B_1$ shows that $B_n$ is neither strongly right nor strongly left Noetherian for every $n\ge1$.
\end{proof}

Since homogeneous generators of an affine associated graded algebra lift to algebra generators, no $B_n$ admits such an exhaustive nonnegative integer filtration.

\begin{remark}
Both families have the same finite number of completely prime proper ideals and are Noetherian and primitive on both sides, as are their nonzero factors. Proposition~\ref{prop:regular} and Corollary~\ref{cor:layers} apply to both. In fact $w_{i+1}\in Q_i\setminus Q_{i+1}$ in Kase's construction \cite[(4.2) and Proposition~4.1]{kase}, so $w_{i+1}$ generates $Q_i$ and its surviving images generate the finite-factor ideals. Regular generators and their core-free principal ideals are thus a common feature. Theorem~\ref{thm:kase} distinguishes the families by finite generation, growth, filtered structure and the strongly Noetherian conditions. We make no claim about the full ideal lattices of scalar extensions of $B_n$ or the absence of explicit faithful simple modules for Kase's factors.
\end{remark}

\subsection{Finite growth and ideal chains}\label{sec:obstruction}

The growth distinction also limits possible extensions to infinite ideal chains. The usual growth inequality (see, for example, \cite{KL}) is that quotienting a prime Noetherian algebra by a nonzero ideal lowers finite Gelfand--Kirillov dimension by at least one. We give a direct proof for the extended definition above and apply this inequality to bound the number of ideals of a fully prime ring.

\begin{proposition}\label{prop:drop}
Let $T$ be a prime right Noetherian $k$-algebra of finite Gelfand--Kirillov dimension and let $J$ be a nonzero proper two-sided ideal. Then
\[
 \GKdim(T/J)\leq\GKdim T-1.
\]
Consequently, if $R$ is a right Noetherian fully prime $k$-algebra of finite Gelfand--Kirillov dimension $d$, then $R$ has at most $\lfloor d\rfloor$ nonzero proper two-sided ideals and is right and left primitive.
\end{proposition}
\begin{proof}
Goldie's theorem gives a regular element $a\in J$. Let $W$ be any finite-dimensional $k$-subspace of $T/J$ containing $1$, and choose a finite-dimensional subspace $V\subseteq T$ containing $1$, $a$, and lifts of a basis of $W$. For each integer $q\ge1$, take elements $u_1,\ldots,u_{m_q}\in V^q$ whose images form a basis of $W^q$, where $m_q=\dim_k W^q$. Their images in $T/aT$ are also linearly independent, since $aT\subseteq J$.

We claim that all $a^i u_j$, with $0\le i\le q$ and $1\le j\le m_q$, are linearly independent. In a relation, reduction modulo $aT$ gives zero coefficients for all terms with $i=0$. Then cancel $a$ on the left, using its regularity, and repeat. Since the claimed independent family lies in $V^{2q}$, we obtain
\[
 \dim_k V^{2q}\ \geq\ (q+1)\dim_k W^q.
\]
Taking logarithmic growth gives $\GKdim(k\langle W\rangle)+1\leq\GKdim(k\langle V\rangle)\leq\GKdim T$. Taking the supremum over $W$ establishes the inequality. In particular, no assumption that $T$ is affine is needed when the extended definition of dimension is used.

Now consider a strict chain of proper ideals of a right Noetherian fully prime ring,
\[
 0=J_0\subsetneq J_1\subsetneq\cdots\subsetneq J_s\subsetneq R.
\]
For each $i<s$, the ring $R/J_i$ is prime and right Noetherian and $J_{i+1}/J_i$ is a nonzero proper ideal. Applying the inequality successively yields
\[
 0\leq\GKdim(R/J_s)\leq\GKdim R-s.
\]
Thus $s\leq\lfloor d\rfloor$. Since the two-sided ideals of a fully prime ring are linearly ordered, existence of more than $\lfloor d\rfloor$ nonzero proper ideals would give a longer finite chain, a contradiction. Hence the lattice is finite. Its Jacobson radical $J(R)$ is idempotent and finitely generated as a right ideal, so $J(R)=J(R)J(R)$ gives $J(R)=0$ by Nakayama's lemma. The annihilators of all simple right modules intersect in $J(R)$, as do those of all simple left modules. On each side some annihilator fails to contain the least nonzero two-sided ideal and is therefore zero. Thus $R$ is primitive on both sides under the right Noetherian hypothesis alone (and the same argument applies if $R$ is left Noetherian).
\end{proof}

\begin{corollary}
A right Noetherian fully prime $k$-algebra with infinitely many two-sided ideals must have infinite Gelfand--Kirillov dimension. In particular, an infinite-chain fully prime Noetherian algebra cannot have an exhaustive nonnegative integer filtration with a commutative affine associated graded algebra and finite-dimensional filtered pieces.
\end{corollary}
\begin{proof}
The first assertion is the contrapositive of Proposition~\ref{prop:drop}. For the second, such a filtration gives finite Gelfand--Kirillov dimension: finite homogeneous generators of the associated graded algebra lift to generators of the algebra, and a word filtration has growth bounded by that of the induced filtration, just as in Theorem~\ref{thm:filtered}. The commutative affine associated graded algebra has finite Krull dimension, so its locally finite graded pieces have finite polynomial growth (equivalently, use a weighted polynomial algebra surjecting onto it). This contradicts the first assertion.
\end{proof}

In our family, the inequality in Proposition~\ref{prop:drop} holds with a drop of exactly two at each step between consecutive proper ideals, since $S_n/P_{n,r}\cong S_{r-1}$. Thus the construction supplies finite-chain domains with a controlled dimension at each stage. This does not exclude an affine infinite-chain example of infinite Gelfand--Kirillov dimension, and it does not decide whether a different construction using the $S_n$ could yield a right or left Noetherian ring with infinite Gelfand--Kirillov dimension. It explains precisely why an extension retaining the finite-growth property cannot work. Here Gelfand--Kirillov dimension concerns growth over the ground field, and should not be confused with the module Krull dimensions computed in \cite[Section~9]{kase} and used to bound ideal chains in \cite[Proposition~2.4]{noethcomp}.

\section{Fully idempotent and almost fully prime rings}

Fully idempotent rings were introduced by Courter \cite{Courter}; see also Jeon, Kim and Lee \cite{JKL}, including their nonsemiprimitive example. Part II proved that every fully idempotent right FBN ring is semisimple Artinian \cite[Theorem~1.5]{tsutsuiII}. If the ring is only assumed fully right bounded, this is false, even with ACC and DCC on two-sided ideals: Example~\ref{ex:finite} is prime and nonsimple. The conclusion about maximal two-sided factors survives, since a simple right bounded ring is simple Artinian.

The elementary example below shows that DCC on two-sided ideals can fail without the fully prime hypothesis. For $C=\prod_{i\ge1}\mathbf F_2$, every element is idempotent and every prime factor is a field, so $C$ is fully idempotent and fully bounded. The ideals $K_n=\{a\in C:a_1=\cdots=a_n=0\}$ form a strictly descending chain; $C$ is regular but not semi-Artinian as we explain below.

\begin{proposition}\label{prop:semiprim}
Every nonzero factor ring of a fully idempotent, fully right bounded ring is a subdirect product of prime rings with nonzero right and left socles, and in particular is semiprimitive.
\end{proposition}
\begin{proof}
Both hypotheses pass to factor rings, so it suffices to prove \(J(R)=0\).
Fix \(0\ne a\in R\). By Zorn's lemma, choose a two-sided ideal \(P\)
maximal among those omitting \(a\). In \(S=R/P\), every nonzero two-sided
ideal contains \(\bar a=a+P\), hence contains \(H=S\bar a S\).
Since \(H^2=H\ne0\), the product of any two nonzero ideals is nonzero.
Thus \(S\) is prime and is right bounded.

Choose a right ideal \(L\) maximal among those omitting \(\bar a\).
It contains no nonzero two-sided ideal of \(S\), so it is not essential.
Take a nonzero right ideal \(D\) disjoint from \(L\). Every right ideal
strictly containing \(L\) contains \(\bar a\). In particular, any nonzero submodule of
\((L+\bar a S)/L\) contains its generator \(\bar a+L\). Thus this module is simple and is contained in \((L+D)/L\cong D\).
Consequently \(S\) has a minimal right ideal and is right primitive
by Lemma~\ref{lem:soc}. By Proposition~\ref{prop:ordinary} (its minimal-ideal argument requires only that the ring be prime), $S$ also has a minimal left ideal and is left primitive. We have found, for every nonzero $a$, an ideal $P$ omitting $a$ with both properties. Intersecting these ideals gives zero, and the diagonal map into the product of these factors is subdirect. The same argument applies to each nonzero quotient.
\end{proof}

\begin{corollary}\label{cor:pffp}
Suppose \(A\) is fully idempotent and fully right bounded, and \(A/P\)
is fully prime for every prime ideal \(P\) of \(A\).
Then \(A\) is von Neumann regular and fully left bounded.
\end{corollary}
\begin{proof}
Each prime factor \(A/P\) satisfies Corollary~\ref{cor:sides}, so it
is regular and left bounded. This proves that $A$ is fully left bounded.
Since every ideal of \(A\) is idempotent, every factor is semiprime:
a nonzero nilpotent ideal cannot be idempotent. In particular,
every proper ideal is semiprime and unions of chains of semiprime
ideals are semiprime (the improper ideal causes no issue).
The regular-prime-factor theorem of Fisher and Snider
\cite[Theorem~1.1]{FSregular} therefore gives regularity.
\end{proof}
This application uses the extra assumption that every two-sided ideal is idempotent;
regularity cannot be inferred for arbitrary rings merely from
regularity of all prime factors \cite{FSregular}.

\begin{theorem}\label{thm:idempsemi}
Let $R$ be fully idempotent. The following are equivalent.
\begin{enumerate}
\item $R$ is fully right bounded and every nonzero factor ring of $R$ has a minimal nonzero two-sided ideal.
\item $R$ is fully left bounded and every nonzero factor ring of $R$ has a minimal nonzero two-sided ideal.
\item $R$ is right semi-Artinian.
\item $R$ is left semi-Artinian.
\end{enumerate}
Under these conditions $R$ is von Neumann regular. In particular a fully idempotent, fully right bounded ring satisfying DCC on two-sided ideals is regular and fully left bounded, without any chain condition on one-sided ideals.
\end{theorem}
\begin{proof}
Assume (1). Every nonzero factor $S$ is fully idempotent and fully right bounded. Let $H$ be a minimal nonzero ideal of $S$, and take $0\ne h\in H$. As in Proposition~\ref{prop:semiprim}, there is a prime ideal $P$ of $S$ maximal among those omitting $h$, with $S/P$ primitive and having nonzero socles on both sides. Because $H$ is minimal, $P\cap H=0$. Its image $(H+P)/P$ is a nonzero ideal and is the least nonzero ideal of $S/P$: every nonzero ideal contains $h+P$ and thus the ideal it generates. By Lemma~\ref{lem:soc} that image is the right socle of $S/P$, and the argument on the opposite side gives the left socle as well. Therefore $H$, isomorphic to that image as an $S$-bimodule, contains a minimal right and a minimal left ideal of $S$.

For a nonzero cyclic right module $R/L$, take $Q=\Ann_R(R/L)$, the largest ideal contained in $L$. The nonzero socle of $R/Q$ is not contained in $L/Q$. Some minimal right ideal has nonzero image in $R/L$, and that image is simple. Thus $R$ is right semi-Artinian, and the same argument on the left shows that $R$ is left semi-Artinian. The proof starting with (2) is the opposite-ring argument.

If $R$ is right semi-Artinian, each prime factor has a minimal right ideal and hence is right and left bounded by the prime-ring argument of Proposition~\ref{prop:ordinary}; in particular $R$ is fully bounded. Each nonzero factor $S$ has a minimal right ideal $V$. Since $S$ is semiprime, $V=eS$ for an idempotent $e$ (the argument establishing this fact for prime rings applies to a semiprime ring as well, since $V^2\ne0$). The ideal $SeS$ is minimal: for a nonzero ideal $J\subseteq SeS$, if $eSJe=0$ then $J^3\subseteq (SeS)J(SeS)=0$, a contradiction; hence $eSJe=eSe$, since $eSe$ is a division ring. Thus $e\in J$ and $J=SeS$. This gives (1) and (2). The proof is similar if $R$ is left semi-Artinian.

Finally, the right socle of any semiprime ring is a regular ideal: each minimal right ideal is generated by an idempotent, and finite sums of such ideals split as in the proof of Corollary~\ref{cor:sides}. Every nonzero factor of $R$ is semiprime and has nonzero socle. A maximal regular ideal exists by Zorn's lemma, and if it were proper, lifting the regular socle of the quotient using the inner-inverse identity in Corollary~\ref{cor:sides} would contradict maximality. Hence $R$ is regular. DCC on ideals ensures the required minimal-ideal condition in all nonzero factors.
\end{proof}

The additional minimal-ideal condition is necessary in the criterion for a ring to be semi-Artinian: for $C=\prod_{i\ge1}\mathbf F_2$, the quotient by the direct sum of the coordinate fields has no atoms in its Boolean algebra of idempotents (split any infinite support into two infinite parts), hence no minimal nonzero ideal. The quotient is nonzero, so $C$ is not semi-Artinian. The ring $C$ is nevertheless fully idempotent, fully bounded and regular. The question of regularity for fully idempotent, fully right bounded rings without additional assumptions is not settled here.

\begin{theorem}\label{thm:almost}
Let $R$ be almost fully prime and fully right bounded. Then:
\begin{enumerate}
\item $R$ is fully left bounded. Its prime radical $N$ equals $J(R)$.
\item If $N\ne0$, then $N$ is the unique minimal nonzero ideal, $N^2=0$, and every nonzero ideal contains $N$. The ring $R/N$ is fully prime, fully bounded, regular and semi-Artinian on both sides, and is primitive on both sides.
\item If $N=0$, then $R$ is fully idempotent, regular and semi-Artinian on both sides. If in addition $R$ is not prime, it has exactly two minimal nonzero ideals $H_1,H_2$, with $H_1\cap H_2=0$, and every nonzero ideal contains at least one of them.
\item In all cases $R$ satisfies DCC on two-sided ideals.
\end{enumerate}
The corresponding assertion for fully left bounded rings is also valid.
\end{theorem}
\begin{proof}
If $R$ is prime, it is fully prime, and the result follows from Theorem~\ref{thm:main} and Corollary~\ref{cor:sides}. Otherwise every prime ideal is nonzero, so its factor ring is fully prime. The factor ring is fully right bounded, and Corollary~\ref{cor:sides} implies that it is regular, primitive on both sides and fully left bounded. Hence $R$ is fully left bounded and every prime ideal is primitive on both sides. Since the prime radical is contained in the Jacobson radical and the latter is the intersection of the primitive ideals, they coincide.

If $N\ne0$, the ring is not semiprime. Choose a nonzero ideal $H$ with $H^2=0$. The ideal $H$ is proper and prime by hypothesis, so $N\subseteq H$; conversely $H$ is contained in every prime ideal, hence $H=N$. Every nonzero proper ideal is prime and therefore contains $N$. This proves (2), applying the fully prime structure theorem to $R/N$.

If $N=0$, every nonzero ideal has nonzero square, and $I^2$ is prime when $I$ is proper and nonzero. Thus $I^2=I$ and $R$ is fully idempotent. If $R$ is nonprime, choose nonzero ideals $H_1,H_2$ with $H_1H_2=0$. Since $R$ is semiprime, $H_1\cap H_2=0$. For any nonzero ideal $D\subseteq H_1$, the ideal $D$ is prime. As $H_2\not\subseteq D$ and $H_1H_2=0$, we obtain $H_1\subseteq D$; thus $H_1$ is minimal and likewise $H_2$. Each nonzero proper ideal is prime, so it contains one of them. These are exactly the two minimal nonzero ideals, and the property that every nonzero factor has a minimal nonzero ideal follows: the factor by a nonzero proper ideal is fully prime and fully bounded, while $R$ itself has the indicated two. Theorem~\ref{thm:idempsemi} shows that $R$ is regular and semi-Artinian on both sides.

To see DCC, the nonzero ideals in the case $N\ne0$ all correspond to ideals of $R/N$, which is fully prime and satisfies DCC. In the nonprime semiprime case, an infinite strictly descending chain of ideals consists of nonzero ideals, each containing at least one of $H_1,H_2$. One of these two ideals is contained in infinitely many terms, hence in all terms of the chain. Passing to the factor by it contradicts Theorem~\ref{thm:main}. The left-handed assertion is obtained by taking opposite rings.
\end{proof}

The alternatives concerning the minimal nonzero ideals are already part of the classification in Part II \cite[Theorems~2.1--2.2]{tsutsuiII}; see also \cite[Theorems~2--3]{survey}. In particular, the two-minimal-ideal case and the linearly ordered nonprime case are not asserted as new. The additional conclusions here are that a fully right bounded almost fully prime ring is fully left bounded, has $J(R)=N$, satisfies DCC on two-sided ideals, and is regular and semi-Artinian on both sides after factoring out $N$, without assuming that the ring is Noetherian on either side.

The two constructions below are the constructions of Part II \cite[Example~2.4]{tsutsuiII}; see also \cite{survey}. In the first, the presentation on $H\oplus S$ is identified with the pullback by $(h,s)\mapsto(s+h,s)$. In the second, interchanging the two coordinates gives the square-zero extension. What we use here is their application to the ordinal family in Theorem~\ref{ex:infinite}, together with the structural conclusions of Theorem~\ref{thm:almost}, rather than a new construction of either type.

\begin{example}\label{ex:pullback}
Let $S=R_\kappa$ be a ring of Theorem~\ref{ex:infinite}, and let $H$ be its least nonzero ideal (if $\kappa=0$, take $H=S=k$). Then the pullback
\[
 B=\{(s,t)\in S\times S:s+H=t+H\}
\]
is semiprime, almost fully prime, nonprime and fully bounded. Its two minimal nonzero ideals are $H\times0$ and $0\times H$; all other nonzero ideals contain $H\times H$ and correspond to ideals of $S/H$. In particular, arbitrary infinite well-ordered tails of ideal lattices occur in almost fully prime nonprime rings satisfying DCC.
\end{example}
\begin{proof}
Both projections are surjective. Their kernels are precisely the two displayed minimal ideals, because $H$ is simple as an $S$-bimodule. They intersect trivially and have zero product. Any ideal meeting either of them nontrivially contains that ideal. If an element $(s,t)$ of an ideal has $s\ne0$, then $(s,t)(h,0)\ne0$ for some $h\in H$: a nonzero element of a prime ring cannot annihilate a nonzero ideal on the right. Thus that ideal contains $H\times0$; similarly $t\ne0$ forces it to contain $0\times H$. If the ideal is not contained in either minimal ideal, its two coordinate projections are nonzero, so it contains their sum. The ideals containing the sum correspond to ideals of $S/H$ via the common quotient map. Each nonzero proper ideal is therefore prime, since the factors by a minimal ideal are isomorphic to $S$, and all factors by ideals containing their sum are nonzero factors of $S/H$. These factors are fully prime and fully bounded. The embedding in $S\times S$ with surjective projections shows that $B$ is semiprime. Now Theorem~\ref{thm:almost} gives regularity and both semi-Artinian conditions.
\end{proof}

\begin{example}\label{ex:sqzero}
With $S$ and $H$ as in Example~\ref{ex:pullback}, form the trivial extension
\[
 A=S\ltimes H,\qquad
 (s,h)(t,g)=(st,sg+ht).
\]
It is a fully bounded, almost fully prime ring with nonzero radical $0\oplus H$, whose square is zero. Its nonzero proper ideals are exactly the inverse images of the proper ideals of $S$ under the projection $A\to S$.
\end{example}
\begin{proof}
The ideal $M=0\oplus H$ is square-zero and simple as a bimodule. If a nonzero ideal $J$ is contained in $M$, then $J=M$. Otherwise it contains some $(s,h)$ with $s\ne0$; multiplication by $(0,g)$ for a suitable $g\in H$ gives $(0,sg)\ne0$ since $S$ is prime. Thus $J$ contains $M$, and the ideal correspondence applies. The resulting nonzero proper ideals are prime because their factors are nonzero factors of $S$, so the ring is almost fully prime; these prime factors also show that it is fully right and fully left bounded. Theorem~\ref{thm:almost} gives $J(A)=M$.
\end{proof}

\section{Comparisons and concluding questions}

The results distinguish several properties that may at first seem
closely related. In the following table, each positive or negative
entry indicating whether the ring is bounded, fully bounded, Goldie or primitive refers to \emph{both}
sides. For the ordinal example we take \(\kappa\geq\omega\).
All examples in the table are fully prime; all except the last are Noetherian on neither side. The final row refers to the affine symmetric invariant family with $n\ge1$. The symbols \(+\) and \(-\) mean yes and no;
a dash means that the property is not asserted here.

\begingroup
\setlength{\tabcolsep}{3.2pt}
\renewcommand{\arraystretch}{1.25}
\begin{center}
\small
\begin{tabular}{@{}lccccccc@{}}
\hline
Ring & \(J=0\) & Prim. & Bdd. & Full bdd. & Goldie & ACC & DCC\\
\hline
Radical chain (Ex.~\ref{ex:radical}) & \(-\)&\(-\)&---&\(-\)&\(+\)&\(-\)&\(+\)\\
Ultrapower factor (Thm.~\ref{ex:ultra}) & \(-\)&\(-\)&\(+\)&\(-\)&\(+\)&---&\(-\)\\
Finitary (Ex.~\ref{ex:finite}) & \(+\)&\(+\)&\(+\)&\(+\)&\(-\)&\(+\)&\(+\)\\
Ordinal (Thm.~\ref{ex:infinite}) & \(+\)&\(+\)&\(+\)&\(+\)&\(-\)&\(-\)&\(+\)\\
Endomorphism (Ex.~\ref{ex:end}) & \(+\)&\(+\)&\(+\)&\(-\)&\(-\)&\(+\)&\(+\)\\
Symmetric invariants (Thm.~\ref{thm:affine}) & \(+\)&\(+\)&\(-\)&\(-\)&\(+\)&\(+\)&\(+\)\\
\hline
\end{tabular}
\end{center}
\endgroup
Here ACC and DCC refer only to two-sided ideals, and the two radical examples
are not fully right or fully left bounded by Corollary~\ref{cor:sides}.
For another comparison, in \cite[Theorem~9.2]{noethcomp} the author
constructs a domain which is neither right nor left Noetherian, is
Goldie and primitive on both sides, and has DCC but not ACC on two-sided
ideals. It is nonsimple, so by Proposition~\ref{prop:ordinary} it is
bounded on neither side. We refer to that work for its proof rather
than repeat it here.

Regularity alone does not imply primitivity even for prime regular rings; see \cite{ABR}.

The preceding comparisons suggest the following questions.

\begin{enumerate}
\item In the ordinarily bounded (rather than fully bounded) case, how
far can the ascending chain condition on principal left ideals in
Theorem~\ref{thm:ordinaryacc} be weakened? In particular, the argument
does not replace it by ACC on principal \emph{right} ideals.
\item For fully idempotent, fully right bounded rings which are not
fully prime, Proposition~\ref{prop:semiprim} gives semiprimitivity of
all factor rings. Corollary~\ref{cor:pffp} and Theorem~\ref{thm:idempsemi} supply regularity under additional hypotheses. Is every fully idempotent, fully right bounded ring von Neumann regular? Is it necessarily fully left bounded?
\end{enumerate}

\noindent\textbf{Declaration of generative AI use.}
OpenAI ChatGPT (GPT-6.2) assisted with some aspects of this study,
including discussions of mathematical results, proof checking, literature searches,
and manuscript preparation. The author has verified the originality and accuracy
of the content, reviewed the applicable terms of use, and confirmed the suitability
of such use for publication. The author takes full responsibility for the integrity
of the work, including the accuracy of the references.


\begin{thebibliography}{99}
\bibitem{ABR}
G. Abrams, J. P. Bell, and K. M. Rangaswamy,
On prime nonprimitive von Neumann regular algebras,
\emph{Trans. Amer. Math. Soc.} \textbf{366} (2014), 2375--2392.

\bibitem{baccella95}
G. Baccella, Semiartinian V-rings and semiartinian von Neumann regular rings,
\emph{J. Algebra} \textbf{173} (1995), 587--612.
\DOI{10.1006/jabr.1995.1104}.

\bibitem{baccella10}
G. Baccella, Representation of artinian partially ordered sets over
semiartinian von Neumann regular algebras,
\emph{J. Algebra} \textbf{323} (2010), 790--838.
\DOI{10.1016/j.jalgebra.2009.11.008}.

\bibitem{baccella23}
G. Baccella, Representation of partially ordered sets over von Neumann
regular algebras. More prime, non-primitive regular rings,
\emph{J. Algebra} \textbf{686} (2026), 38--100. \DOI{10.1016/j.jalgebra.2025.08.005}.

\bibitem{Bavula}
V. V. Bavula, Generalized Weyl algebras and their representations,
\emph{St. Petersburg Math. J.} \textbf{4} (1993), 71--92.

\bibitem{BEG}
Y.~Berest, P.~Etingof and V.~Ginzburg, Finite-dimensional representations of rational Cherednik algebras, \emph{Int. Math. Res. Not.} (2003), no.~19, 1053--1088.

\bibitem{blair}
W. D. Blair and H. Tsutsui, Fully prime rings, \emph{Comm. Algebra}
\textbf{22} (1994), 5389--5400. \DOI{10.1080/00927879408825136}.

\bibitem{ChattersGinn}
A. W. Chatters and S. M. Ginn,
Rings generated by their regular elements,
\emph{Glasgow Math. J.} \textbf{25} (1984), 1--5.
\DOI{10.1017/S0017089500005334}.

\bibitem{Courter}
R.~C. Courter, Rings all of whose factor rings are semi-prime,
\emph{Canad. Math. Bull.} \textbf{12} (1969), 417--426.
\DOI{10.4153/CMB-1969-052-2}.
 
\bibitem{EG}
P.~Etingof and V.~Ginzburg, Symplectic reflection algebras, Calogero--Moser space, and deformed Harish-Chandra homomorphism, \emph{Invent. Math.} \textbf{147} (2002), 243--348.

\bibitem{FS}
J. W. Fisher and R. L. Snider, Prime von Neumann regular rings and
primitive group algebras, \emph{Proc. Amer. Math. Soc.} \textbf{44}
(1974), 244--250. \DOI{10.1090/S0002-9939-1974-0342551-9}.

\bibitem{FSregular}
J. W. Fisher and R. L. Snider, On the von Neumann regularity of rings
with regular prime factor rings, \emph{Pacific J. Math.} \textbf{54}
(1974), 135--144.

\bibitem{FSinvariants}
V.~Futorny and J.~Schwarz, Holonomic modules for rings of invariant differential operators, \emph{Internat. J. Algebra Comput.} \textbf{31} (2021), 605--622.

\bibitem{Gogic}
I. Gogi\'c, On the ideal structure of the tensor product of nearly simple algebras,
\emph{Comm. Algebra} \textbf{48} (2020), 2248--2257. \DOI{10.1080/00927872.2019.1710842}.

\bibitem{GR}
J.~Gaddis and D.~Rosso, Fixed rings of twisted generalized Weyl algebras, \emph{J. Pure Appl. Algebra} \textbf{227} (2023), 107257.

\bibitem{Hirano}
Y.~Hirano, On rings all of whose factor rings are integral domains, \emph{J. Austral. Math. Soc. Ser. A} \textbf{55} (1993), 325--333.

\bibitem{JKL}
Y.~C. Jeon, N.~K. Kim, and Y. Lee, On fully idempotent rings,
\emph{Bull. Korean Math. Soc.} \textbf{47} (2010), 715--726.
\DOI{10.4134/BKMS.2010.47.4.715}.
 
\bibitem{kase}
R. Kase, A Noetherian domain with an infinite descending chain
of completely prime ideals, Hexagon preprint 2612.03754v3 (2026),
\url{https://hexagonmath.org/2612.03754v3}.

\bibitem{KL}
G.~R.~Krause and T.~H.~Lenagan, \emph{Growth of Algebras and Gelfand--Kirillov Dimension}, revised edition, Graduate Studies in Mathematics, vol.~22, American Mathematical Society, Providence, RI, 2000.

\bibitem{Losev}
I.~Losev, Completions of symplectic reflection algebras, \emph{Selecta Math. (N.S.)} \textbf{18} (2012), 179--251.

\bibitem{chain}
R. Mazurek and E. Roszkowska, Examples of chain domains,
\emph{Proc. Amer. Math. Soc.} \textbf{126} (1998), 661--667.
\DOI{10.1090/S0002-9939-98-04127-6}.

\bibitem{rowen}
L. H. Rowen, \emph{Ring Theory}, vol.~I, Pure and Applied Mathematics
127, Academic Press, Boston, 1988.

\bibitem{Schwarz}
J.~Schwarz, Characteristic free Galois rings and generalized Weyl algebras, arXiv:2601.10346v2 (2026), \url{https://arxiv.org/abs/2601.10346v2}.

\bibitem{tsutsuiII}
H. Tsutsui, Fully prime rings.~II, \emph{Comm. Algebra} \textbf{24}
(1996), 2981--2989.

\bibitem{survey}
H. Tsutsui, Fully prime rings and related rings, \emph{Proceedings of
the 29th Symposium on Ring Theory}, 1997, 139--145.

\bibitem{superprime}
H. Tsutsui, Superprime rings, \emph{RIMS K\^oky\^uroku} \textbf{2130}
(2019), 21--22.

\bibitem{Tsutsui2014}
H.~Tsutsui, The structure of fully prime rings under ascending chain conditions, \emph{RIMS K\^oky\^uroku} \textbf{1915} (2014), 69--73.

\bibitem{TsutsuiEMI2023}
H.~Tsutsui, Right Noetherian ring in which every ideal is prime,
\emph{Proceedings of the Exchange of Mathematical Ideas 2023}, 87--91.

\bibitem{onesided}
H. Tsutsui, On one-sided ideal structure of rings in which every proper
ideal is prime, \emph{JP J. Algebra Number Theory Appl.} \textbf{64}
(2025), 1--10. \DOI{10.17654/0972555525001}.

\bibitem{TsutsuiRIMS2026}
H.~Tsutsui, Rings in which every left ideal is idempotent and the set of ideals is linearly ordered,
\emph{RIMS K\^oky\^uroku} \textbf{2334} (2026), 107--110. \DOI{10.17983/303564}.

\bibitem{noethcomp}
H. Tsutsui, Primitive Noetherian fully prime rings with infinitely many
ideals, arXiv:2612.43077 (2026).
\bibitem{WL}
J.~Waldron and L.~D.~Loveridge, Skew Hecke algebras,
\emph{Comm. Algebra} \textbf{53} (2025), 4624--4648. \DOI{10.1080/00927872.2025.2492345}.
\end{thebibliography}
\end{document}